\documentclass[10pt,twoside]{article}
\usepackage[T1]{fontenc}
\usepackage{textcomp}
\usepackage{mathrsfs}
\usepackage{amsmath}
\usepackage{amssymb}
\usepackage{fancyhdr}
\usepackage{latexsym}
\usepackage{bbding}
\usepackage{mathrsfs}
\usepackage{wasysym}
\usepackage[pagewise]{lineno}
\usepackage{multicol,graphics}
\usepackage{xcolor}
\usepackage[width=158mm,top=25.5mm,bottom=25.5mm,headheight=15pt,headsep=12pt,footskip=26pt]{geometry}
\usepackage{fancyhdr,tikz,needspace}
\usetikzlibrary{arrows.meta,decorations.pathreplacing}
\usepackage[font=small,labelfont=bf,skip=6pt]{caption}
\usepackage{titlesec}
\usepackage[unicode,hidelinks,bookmarksnumbered=true,bookmarksdepth=2]{hyperref}

\RequirePackage{times}

\def\XXint#1#2#3{{\setbox0=\hbox{$#1{#2#3}{\int}$ }
		\vcenter{\hbox{$#2#3$ }}\kern-.6\wd0}}

\newtheorem{theorem}{Theorem}[section]
\newtheorem{lemma}[theorem]{Lemma}
\newtheorem{proposition}[theorem]{Proposition}
\newtheorem{corollary}[theorem]{Corollary}
\newtheorem{remark}[theorem]{Remark}

\BeforeBeginEnvironment{theorem}{\needspace{8\baselineskip}}
\BeforeBeginEnvironment{lemma}{\needspace{7\baselineskip}}
\BeforeBeginEnvironment{corollary}{\needspace{6\baselineskip}}
\BeforeBeginEnvironment{proposition}{\needspace{7\baselineskip}}

\newcommand{\arxiv}[1]{\href{https://arxiv.org/abs/#1}{arXiv:#1}}
\newcommand{\step}[1]{\par\medskip\noindent\textbf{#1}\enspace\ignorespaces}
\newcommand{\curl}{\operatorname{curl}}
\newcommand{\eL}{\mathcal L}
\newcommand{\Ex}{\mathrm E}
\makeatletter
\makeatletter
\renewcommand{\maketitle}{%
\thispagestyle{plain}%
\begingroup
\renewcommand\thefootnote{\@fnsymbol\c@footnote}%
\def\@makefnmark{\rlap{\@textsuperscript{\normalfont\@thefnmark}}}%
\begin{center}
{\fontsize{16.3}{20.7}\selectfont\bfseries\@title\par}
\vskip 1.0em
{\normalsize\scshape\@author\par}
\vskip 0.5em
{\small\@date\par}
\end{center}\par
\@thanks
\endgroup
\setcounter{footnote}{0}%
}
\makeatother

\newenvironment{proof}[1][Proof]{\noindent\textbf{#1.} }{\hfill $\Box$}

\allowdisplaybreaks[4]

\makeatletter
\begin{document}

\title{Double-Exponential Quantitative Regularity for the Three-Dimensional Navier--Stokes Equations}
\author{{\sc Qiao Liu  and Chao Meng} \thanks{School of Mathematics and Statistics, HNP-LAMA, Central South University, Changsha, Hunan 410083, P. R. China.
			E-mail: \texttt{liuqiaomath@csu.edu.cn; liuqao2005@163.com. (Q.Liu)};  \texttt{mc-public@csu.edu.cn (C. Meng)}	
}  }
	\date{2026.12.11}
	\maketitle	

	\begin{abstract}
Let $T>0$ and let $u$ be a classical solution of the unforced incompressible Navier--Stokes equations on $[0,T]\times\mathbb R^3$ with unit viscosity. If $\sup_{0\le t\le T}\|u(t)\|_3\le A$ and $A\ge2$, then
\[
  \sqrt T\,\|u(T)\|_\infty \le \exp\!\big(\exp(CA^{805})\big)
\]
with an absolute constant $C$. The key estimate is a lower bound for the cubic mass at the terminal time. Fix a unit vector $e$ and a point $x_0$ with $M=|u(T,x_0)|>0$. For all sufficiently large $A$ and every $2/M\le r\le\sqrt{T/2}$, we prove that
\[
 \int_{r<(x-x_0)\cdot e<A^{405}r}|u(T,x)|^3\,\mathrm{d}x\ge \exp(-A^{805}).
\]
Summing over disjoint slabs gives the speed bound. At each scale we find a regular slab in at most $CA^3$ steps by tracking displacement only in the direction $e$. The stopping rule ensures that the slab remains regular throughout a time interval of vorticity concentration. A Carleman estimate retains an exponential weight in the longitudinal direction, which allows us to iterate the estimate back to that interval. We also obtain bounds for all spatial derivatives and a lower bound of order $(\log\log(T_* /(T_*-t)))^{1/805}$ for $\|u(t)\|_3$ along a sequence of times approaching any finite blow-up time $T_*$.
	\end{abstract}
	\smallbreak
	
	\smallskip
	
	
\section{Introduction and main results}
\label{sec:intro}
We study the unforced incompressible Navier--Stokes equations on $\mathbb R^3$ with viscosity one,
\begin{equation}\label{eq:NS}
 \partial_tu-\Delta u+\operatorname{div}(u\otimes u)+\nabla p=0,
 \qquad \operatorname{div}u=0 .
\end{equation}
We estimate the dimensionless speed $\sqrt T\,\|u(T)\|_\infty$ solely in terms of a single quantity, the critical norm $\sup_{0\le t\le T}\|u(t)\|_3$. Our bound is double exponential and requires no symmetry assumption. The main step is to show that a large speed at $(T,x_0)$ forces a quantitative lower bound on the integral of $|u(T)|^3$ in each of a family of disjoint slabs on one side of $x_0$.
\smallbreak

The time interval in the hypothesis is essential. For $\lambda>0$ the rescaled fields $u_\lambda(t,x)=\lambda u(\lambda^2t,\lambda x)$ and $p_\lambda(t,x)=\lambda^2p(\lambda^2t,\lambda x)$ solve \eqref{eq:NS} on the rescaled interval. A change of variables gives
\[
 \|u_\lambda(t)\|_q=\lambda^{1-3/q}\|u(\lambda^2t)\|_q,\qquad
 \sqrt{T/\lambda^2}\,\|u_\lambda(T/\lambda^2)\|_\infty=\sqrt T\,\|u(T)\|_\infty .
\]
At $q=3$, spatial dilation preserves the cubic integral of a single velocity field while multiplying its $L^\infty$ norm by $\lambda$. The time evolution supplies the missing information by relating a large value at time $T$ to the distribution of the cubic integral at that same time.
\smallbreak

The regularity problem goes back to Leray \cite{Le}. The Prodi--Serrin criteria \cite{P,S} and Kato's critical-space theory \cite{Ka} relate regularity to integrability at the natural scaling of \eqref{eq:NS}. Escauriaza, Seregin and \v Sver\'ak \cite[Theorem~1.3]{ESS2} established regularity at the $L^\infty_tL^3_x$ endpoint using backward uniqueness. See also \cite{ESS1} for the parabolic uniqueness theorem. Gallagher, Koch and Planchon \cite{GKP} gave a proof by profile decomposition. For whole-space energy solutions with smooth, compactly supported solenoidal data, Seregin \cite[Theorem~1.1]{Se} proved that $\|u(t)\|_3$ tends to infinity at a first finite blow-up time. The rate estimate below concerns a limsup after normalization.
\smallbreak

\subsection{Solution class, notation and main theorems}
Following Tao \cite{T}, we call $(u,p)$ a classical solution if it solves \eqref{eq:NS} smoothly and, on each compact time subinterval, $u,p$ and all their mixed space-time derivatives belong to $L^\infty_tL^2_x$. At an included endpoint we take one-sided derivatives. The $L^2_x$ condition fixes the pressure.  Fatou's lemma and pointwise continuity extend the essential $L^2_x$ bounds to every time. Integration of the time derivatives then gives continuity into $H^m$ for every integer $m\ge0$. The quantitative bounds below are independent of the energy and higher Sobolev norms.
\smallbreak

Write $\omega=\curl u$ and $(\operatorname{div}F)_i=\partial_j F_{ij}$, with repeated spatial indices summed. We write $\lvert\cdot\rvert$ for the Euclidean norm of a vector or tensor. With no domain indicated, $L^p$ and $H^m$ refer to $\mathbb R^3$. In particular, $\|u(t)\|_{p}=\|u(t,\cdot)\|_{L^p(\mathbb R^3)}$. For $Q=I\times B$ and $1\le p\le\infty$, set
\[
 \|f\|_{L_t^q L_x^p(Q)}
 =\begin{cases}
 \displaystyle\Big(\int_I \|f(t,\cdot)\|_{L^p(B)}^q\,\mathrm{d}t\Big)^{1/q},
   & 1\le q<\infty,\\[5pt]
 \displaystyle\operatorname*{ess\,sup}_{t\in I}\,\|f(t,\cdot)\|_{L^p(B)},
   & q=\infty .
 \end{cases}
\]
Thus $\|f\|_{L_t^p L_x^p(Q)}=\|f\|_{L^p(Q)}$. For classical solutions, continuity in $H^1$ implies continuity in $L^3$, so the essential supremum in time in the critical norm equals the supremum in \eqref{eq:critical}. Positive absolute constants $C,c$ may change from line to line. We write $X\lesssim Y$ for $X\le CY$ and $X\asymp Y$ for two-sided bounds. Subscripts indicate additional dependence. Logarithms are natural unless specified.
\smallbreak

We first prove the estimates with explicit, nonoptimal exponents. The linear estimate used at this stage allows bounded lower-order coefficients. In Proposition \ref{prop:mass}, $P_0$ controls the slab width and $Q_0$ determines the mass lower bound. Set
\begin{equation}\label{eq:powers}
 D_0=2^{52},\qquad F_0=2D_0+175,\qquad P_0=F_0+5,\qquad Q_0=2F_0+7 .
\end{equation}

\begin{theorem}[Double-exponential regularity]\label{thm:regularity}
There exist absolute constants $A_0,C\ge2$ with the following property. Let $T>0$ and let a classical solution on $[0,T]$ satisfy
\begin{equation}\label{eq:critical}
 \sup_{0\le s\le T}\|u(s)\|_3\le A,\qquad A\ge2 .
\end{equation}
Then $\sqrt T\,\|u(T)\|_\infty\le\exp\!\big(\exp(CA^{Q_0})\big)$. More precisely, for $A\ge A_0$,
\begin{equation}\label{eq:precise}
 \sqrt T\,\|u(T)\|_\infty
 \le 2\sqrt2\,\exp\!\left(P_0 A^3\log A\,\exp(A^{Q_0})\right).
\end{equation}
\end{theorem}

\begin{theorem}[Double-logarithmic blow-up criterion]\label{thm:blowup}
Let $[0,T_*)$ be the maximal forward interval of existence of a classical solution, with $0<T_*<\infty$. Put
\begin{equation}\label{eq:logs}
 \mathcal H(t)=\log\!\left(e^e+\frac{T_*}{T_*-t}\right),
 \qquad \Lambda(t)=\log\mathcal H(t).
\end{equation}
Then
\begin{equation}\label{eq:limsup}
 \limsup_{t\uparrow T_*}\frac{\|u(t)\|_3}{\Lambda(t)^{1/Q_0}}\ge1 .
\end{equation}
In particular, for every $0<\gamma<1/Q_0$,
\begin{equation}\label{eq:subcritical}
 \limsup_{t\uparrow T_*}\frac{\|u(t)\|_3}{\Lambda(t)^\gamma}=+\infty .
\end{equation}
\end{theorem}

As $t\uparrow T_*$, $\Lambda(t)\sim\log\log(T_* /(T_*-t))$. By \eqref{eq:limsup}, there exist $t_n\uparrow T_*$ with
\[
 \|u(t_n)\|_3\ge (1-o(1))\,\Lambda(t_n)^{1/Q_0}.
\]
The lower bound $1$ in \eqref{eq:limsup} follows from the coefficient of $A^{Q_0}$ in the inner exponential of \eqref{eq:precise}. It is not asserted to be optimal.
\smallbreak

\noindent\textbf{Improved exponents.} Sections~\ref{sec:local}--\ref{sec:mass} use $(P_0,Q_0)$. Rescaling the short interval supplied by the stopping rule makes the lower-order coefficients small. Proposition~\ref{prop:improve} uses this fact to replace $(P_0,Q_0)$ by $(405,805)$ in both theorems and in the next proposition. In particular, \eqref{eq:limsup} holds with exponent $1/805$.

\needspace{11\baselineskip}
\subsection{Critical mass at one scale}
For $a<b$ let $\mathcal S(a,b)=\{x\in\mathbb R^3:a<x_1<b\}$. Its cross section is all of $\mathbb R^2$. We call $\int_\Omega|u(t,x)|^3\,\mathrm{d}x$ the critical mass of $\Omega$ at time $t$.

\begin{proposition}[Cubic mass in a slab at one scale]\label{prop:mass}
There is an absolute $A_0\ge2$ such that for every $A\ge A_0$ and every classical solution on $[-2,0]$ with $\sup_{-2\le t\le0}\|u(t)\|_3\le A$,
\begin{equation}\label{eq:mass}
 |u(0,0)|\ge2\quad\Longrightarrow\quad
 \int_{\mathcal S(1,A^{P_0})}|u(0,x)|^3\,\mathrm{d}x\ge \exp(-A^{Q_0}).
\end{equation}
\end{proposition}

Fix a unit vector $e$ before choosing the scales. By rotation invariance, \eqref{eq:mass} holds with $x_1$ replaced by $x\cdot e$. We use the same $e$ at every scale. The transverse position of the stopping point may vary freely.
\smallbreak

To see how the two exponents enter the speed bound, take $(P,Q)=(P_0,Q_0)$ or $(405,805)$ and let $A$ be sufficiently large. Suppose $M=|u(T,x_0)|$ satisfies $M\sqrt T>2\sqrt2$. For $2/M\le r\le\sqrt{T/2}$, the field $r u(T+r^2t,x_0+rx)$ is defined on $[-2,0]$ and has speed at least $2$ at $(0,0)$. The corresponding form of \eqref{eq:mass} gives
\[
  \int_{r<(x-x_0)\cdot e<A^P r}|u(T,x)|^3\,\mathrm{d}x\ \ge\ \exp(-A^Q) .
\]
Let $n$ be the number of admissible radii $r_j=(2/M)A^{Pj}$ with $j\ge0$. Since $A^P r_j=r_{j+1}$, the corresponding open slabs are disjoint. At time $T$ their masses sum to at most $A^3$, so $n\le A^3\exp(A^Q)$. The first excluded radius satisfies $(2/M)A^{Pn}>\sqrt{T/2}$. Hence
\[
 \log\frac{M\sqrt T}{2\sqrt2}<Pn\log A\le P A^3\log A\,\exp(A^Q).
\]
\smallbreak

\subsection{Quantitative regularity in annuli and slabs}
Write $\Ex_1(q)=e^q$ and $\Ex_{k+1}(q)=\exp(\Ex_k(q))$.  Tao \cite[Theorem~1.2]{T} proved that classical solutions satisfying \eqref{eq:critical} obey
\[
 t^{(j+1)/2}\|\nabla^j u(t)\|_\infty+
 t^{(j+2)/2}\|\nabla^j\omega(t)\|_\infty
 \le \Ex_3(C A^C),\quad j=0,1,\quad 0<t\le T.
\]
Tao also describes the extension to higher derivatives in \cite[Remark~1.3]{T}. For every fixed integer $j\ge0$,  Proposition~\ref{prop:improve} and Corollary~\ref{cor:derivatives} below give the same time powers with the double-exponential bound $\Ex_2(C_j A^{805})$ on the right.
\smallbreak

The two bounds impose different necessary growth conditions on the critical norm near a finite blow-up time $T_*$. Put $\tau_*(t)=T_* /(T_*-t)$. Tao \cite[Theorem~1.4]{T} proved that, as $t\uparrow T_*$, the limsup of $\|u(t)\|_{3}/(\log\log\log \tau_*(t))^c$ is infinite for some absolute $c>0$. Replacing $1/(T_*-t)$ by $\tau_*(t)$ leaves the triple logarithm asymptotically unchanged. Since $\Lambda(t)\sim\log\log \tau_*(t)$, Proposition~\ref{prop:improve} gives a double-logarithmic condition. The limsup of $\|u(t)\|_{3}/\Lambda(t)^\gamma$ is infinite for every $0<\gamma<1/805$. At $\gamma=1/805$ the limsup is at least $1$.

\smallbreak

Both proofs sum lower bounds for the cubic mass at a common terminal time. The location of the regular region determines how far one must propagate a lower bound for the vorticity. In the proof of \cite[Theorem~5.1]{T}, Tao starts from a large frequency component $N_0^{-1}|P_{N_0}u(t_0,x_0)|$ and traces concentration back in time. Here $P_{N_0}$ is a Littlewood--Paley projection to frequencies $|\xi|\asymp N_0$. For sufficiently large $A$, $0<T'<T/2$ and $R_0\ge\sqrt{T'}$, \cite[Proposition~3.1(vi)]{T} gives a regular annulus on $[t_0-T',t_0]$ with inner radius $R$ satisfying
\[
 R_0\le R\le \exp(CA^C)R_0 .
\]
As explained in \cite[Remark~1.5]{T}, the three exponentials arise from the choice of a regular spatial scale, quantitative propagation by Carleman estimates, and the count of disjoint scales. 
\smallbreak

We start from a point of large speed and fix the slab width $L$ in advance. Each move increases the first coordinate by at least $4$ and at most $4+L$, and Lemma~\ref{lem:stop} limits the number of moves to $CA^3$. The distance from the origin to the far face is therefore at most $CA^3(4+L)$, independently of any transverse motion. The last exceptional point may occur before the observation time. The time margin in the stopping rule allows us to bridge this gap by iterating a weighted estimate on successively narrower slabs containing the same target ball. Section~\ref{sec:height} compares the resulting mass bounds and the two scale counts.
\smallbreak

Barker and Prange \cite{BPL,BP} developed local smoothing and concentration estimates in physical space. See also their survey \cite{Survey} and Barker's localized estimates for suitable weak solutions \cite{B}. Lei and Ren \cite[Theorem~B]{LR} found a regular strip inside a local cylinder and gave a quantitative lower bound for its width. Lemma~\ref{lem:stop} prescribes the width in advance, allows the full transverse plane and controls the separation in reverse time between the last exceptional point and the end of the search interval. Palasek \cite[Theorems~1 and 2]{Pa} proved double-exponential bounds and a double-logarithmic blow-up criterion assuming control of $r_\perp^{1-3/q}u$ in $L^\infty_t L^q_x$, where $r_\perp=(x_1^2+x_2^2)^{1/2}$. His results cover $3<q<\infty$ and, under axisymmetry, $2<q\le3$. At $q=3$ the weight is constant. The theorems assume axisymmetry in this case, which \cite[Remark~1]{Pa} relaxes to two-sided comparability of $|u|$ with an axisymmetric function.
Other results concern axisymmetric solutions under a weak $L^3$ bound \cite{OP}, higher dimensions \cite{PaD} and Lorentz spaces $L^{3,q}$, $3\le q<\infty$ \cite{FHW}. Hu et al. \cite[Theorem~1.1]{HNNZ} obtained quantitative derivative estimates under joint bounds on a critical Besov norm and a negative-order Sobolev norm.
\smallbreak

\subsection{The stopping rule and the weighted slab estimate}
The last exceptional point may precede the terminal time. To bridge this gap, we need a regular slab that persists through the interval of concentration and an estimate whose output weight can be used at the next step. The argument has three parts.

\step{A stopping rule with a time margin.}
In reverse time $s=-t$, we look for points where the sum $\mathcal K(-s,x)$ in \eqref{eq:detector} exceeds one. Each move increases the first coordinate by at least $4$ and extends the search horizon by $h_0=A^{-5}$. Local regularity bounds the number of moves by $CA^3$. At termination, Lemma~\ref{lem:stop} gives an exceptional point $P_*=(s_*,x_*)$ and a regular slab on $[0,S]$ with $S-s_*\ge h_0$. Thus the slab remains regular throughout the interval $[s_*+h_0/4,s_*+h_0/2]$ of vorticity concentration given by Lemma~\ref{lem:back}.

\step{Retention of the longitudinal weight.}
Starting from a trace bound at $s=0$ with weight $e^{b_+x}$ and a uniform bound on each cross section, Proposition~\ref{prop:slab} controls a space-time integral with weight $e^{b_-x/16}$ on a narrower slab. Here $x$ is the longitudinal coordinate and $b_-/b_+$ is fixed. An integrable transverse factor permits the use of the entire cross section. After a time slice is selected and the remaining interval is rescaled, the output weight dominates the next input weight by \eqref{eq:iter-comparison}. For small coefficients, Lemma~\ref{lem:half} provides control over half of the remaining time in each application.

\begin{figure}[htbp]
\centering
\begin{tikzpicture}[
  x=1cm,y=1cm,>=Stealth,line cap=round,line join=round,
  font=\footnotesize, every node/.style={align=center},
  axis/.style={-{Stealth[length=2mm]},line width=.62pt},
  guide/.style={densely dotted,line width=.46pt},
  flow/.style={-{Stealth[length=2.2mm,width=1.7mm]},line width=.95pt},
  span/.style={{Stealth[length=1.6mm]}-{Stealth[length=1.6mm]},line width=.48pt}
]
\draw[axis] (0,0)--(13.56,0) node[right] {$x_1$};
\draw[axis] (0,.29)--(0,-5.44) node[below] {$s=-t$};
\draw[line width=.64pt] (4.65,0)--(4.65,-5.12)--(12.84,-5.12)--(12.84,0);
\draw[guide] (0,-5.12)--(4.65,-5.12)
 (0,-1.31)--(3.15,-1.31) (3.15,0)--(3.15,-1.31)
 (3.15,-4.02)--(3.15,-4.94) (9.15,-3.64)--(9.15,-4.94);
\draw[guide] (0,-3.02)--(13.10,-3.02) (0,-3.64)--(13.10,-3.64)
 (0,-4.30)--(13.10,-4.30);
\draw[decorate,decoration={brace,amplitude=3pt}] (13.12,-3.02)--(13.12,-4.30)
 node[midway,right=4pt] {$-I$};
\node[left=3.4pt] at (0,-3.33) {$-I^+$};
\draw[decorate,decoration={brace,amplitude=2.2pt}] (-.03,-3.64)--(-.03,-3.02);
\fill (0,0) circle (1.85pt) node[above left] {$0$};
\node[left] at (0,-1.31) {$s_*$};
\node[left] at (0,-5.12) {$S$};
\node[above] at (3.15,0) {$x_{*,1}$};
\fill (3.15,-1.31) circle (2.2pt) node[above right,inner sep=3pt] {$P_*$};
\draw[span] (3.15,-.52)--node[above,inner sep=1pt] {$4$}(4.65,-.52);
\draw[line width=.4pt] (4.65,0)--(4.65,.65) (12.84,0)--(12.84,.65);
\draw[span] (4.65,.43)--node[above,inner sep=1.5pt] {$L$}(12.84,.43);
\draw[span] (3.15,-4.73)--node[above,inner sep=1.5pt] {$d$}(9.15,-4.73);
\node[anchor=west] at (4.88,-.46) {Regular slab};
\draw[flow] (3.15,-1.40)--(3.15,-3.99);
\node[anchor=east] at (3.04,-2.16) {Concentration};
\draw[flow] (3.19,-4.03)--(6.05,-3.34);
\node[anchor=south] at (6.93,-3.00) {Gaussian transfer};
\draw[flow,dash pattern=on 4pt off 2.3pt] (9.15,-.06)--(9.15,-2.94);
\foreach \y in {-.76,-1.37,-1.87,-2.27,-2.59}{
 \draw[line width=.54pt] (8.99,\y)--(9.31,\y);}
\node[anchor=west,align=left] at (9.39,-1.56) {Iteration from\\the trace at $s=0$};
\draw[line width=1.03pt] (6.15,-3.02) rectangle (12.15,-3.64);
\node at (9.15,-3.33) {$(-I^+)\times\mathcal D$};
\end{tikzpicture}
\caption{Reverse time increases downwards. The solid arrows indicate vorticity concentration before $P_*$ in physical time and subsequent Gaussian propagation during $I$. The dashed arrow shows the iteration under the assumption of a small trace at $s=0$. The bold rectangle is the projection of $(-I^+)\times\mathcal D$ onto the $(x_1,s)$ plane. Here $I^+$ is the later half of $I$ in physical time and $\mathcal D$ is the ball in \eqref{eq:target-ball}. The scales are schematic.}
\label{fig:route}
\end{figure}
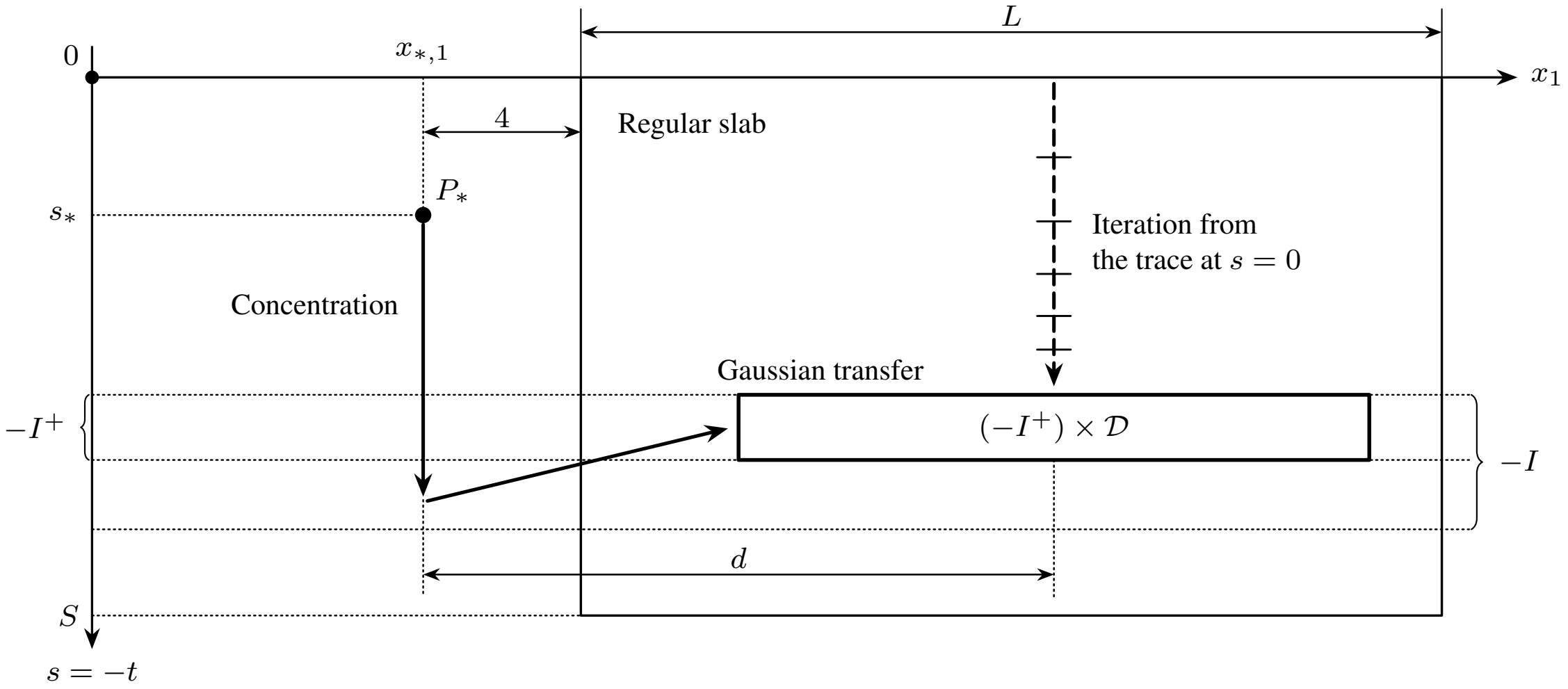

\step{Comparison on one space-time set.}
During a short interval $I$ of whole-space regularity, a Gaussian estimate transfers the vorticity lower bound to a ball $\mathcal D$ inside the slab. In the proof of Lemma~\ref{lem:terminal}, we write the lower bound of Lemma~\ref{lem:target} in reverse time and compare it with \eqref{eq:target-upper} on $(-I^+)\times\mathcal D$ (Figure~\ref{fig:route}). This rules out a small weighted trace at $s=0$. Section~\ref{sec:mass} converts the resulting enstrophy bound into cubic velocity mass. The local estimates, harmonic analysis and continuation criterion are given in Appendices~\ref{app:local}--\ref{app:cont}.

\section{Local regularity and backward vorticity concentration}\label{sec:local}
This section supplies two inputs for the stopping argument. If the sum of the four quantities in \eqref{eq:detector} exceeds one at a point, a local enstrophy lower bound holds at every time in a prescribed earlier interval. Within that interval we then select a shorter interval on which the solution is regular throughout space, with explicit bounds.

\subsection{A local criterion and two whole-space estimates}
For $y\in\mathbb R^3$, $r>0$ and $b\in\mathbb R$, define the open spatial ball and the backward parabolic cylinder by
\[
 B(y,r)=\{x\in\mathbb R^3:|x-y|<r\},\qquad
 Q_r(b,y)=(b-r^2,b)\times B(y,r).
\]
Write $B_r=B(0,r)$ and $Q_r=Q_r(0,0)$. For almost every $t\in(b-r^2,b)$ let
\[
 (p)_{B(y,r)}(t)=\frac{1}{|B(y,r)|}\int_{B(y,r)}p(t,x)\,\mathrm{d}x .
\]
For a fixed top center $(b,y)$, set
\[
\begin{aligned}
 U_{b,y}(r)&=r^{-2/3}\|u\|_{L^3(Q_r(b,y))},\\
 \Pi_{b,y}(r)&=r^{-4/3}\|p-(p)_{B(y,r)}\|_{L^{3/2}(Q_r(b,y))},\\
 Y_{b,y}(r)&=U_{b,y}(r)+\Pi_{b,y}(r).
\end{aligned}
\]
We omit the subscripts $(b,y)$ on these three quantities when the top center is clear.
For local smallness criteria see \cite{CKN,L}. For suitable weak solutions, Barker and Prange \cite[Proposition~18, arXiv v3]{BP} bound $u$, $\nabla u$ and $\nabla\omega$ on the smaller unit-scale cylinder by a constant times the cube root of the small integral. Subtracting the spatial mean of the pressure at each time preserves the local energy inequality by incompressibility. The cube root then equals $(U^3+\Pi^{3/2})^{1/3}\asymp U+\Pi^{1/2}$. For smooth solutions we prove a bound linear in both $U$ and $\Pi$.

\begin{lemma}[Local smallness and spatial derivatives]
\label{lem:epsilon}
There exist absolute constants $\varepsilon>0$ and $C<\infty$ with the following property. Let $(u,p)$ be a smooth solution of \eqref{eq:NS} in $Q_r(b,y)$ with $u\in L^3(Q_r(b,y))$ and $p\in L^{3/2}(Q_r(b,y))$. If $Y_{b,y}(r)\le\varepsilon$, then throughout $Q_{r/4}(b,y)$ we have
\begin{equation}\label{eq:eps}
 r|u|+r^2(|\nabla u|+|\omega|)+r^3|\nabla\omega|\le C Y(r).
\end{equation}
If the solution is smooth up to the top face, the estimate extends to $\{b\}\times B(y,r/4)$.
\end{lemma}

Appendix~\ref{app:local} proves Lemma~\ref{lem:epsilon}. The factor $Y(r)$ is crucial in Lemma~\ref{lem:back}. When we undo a parabolic rescaling over a time interval of length $h$, the estimate for $\nabla\omega$ loses a factor of $h^{-3/2}$. A fixed unit-scale bound would not compensate for this loss.
For a whole-space classical solution, taking the divergence of \eqref{eq:NS} and applying Appendix~\ref{app:harm} gives $p=T_{ij}(u_i u_j)$. Indeed, at each time $u\in H^1\subset L^2\cap L^6$, so interpolation gives $u\in L^4$ and hence $u_i u_j\in L^2$. The difference between the pressure and the multiplier expression is therefore harmonic and in $L^2$, so it vanishes. Only finiteness of these norms is used here. Set
\begin{equation}\label{eq:F}
 f_{\mathrm{NS}}=|u|^3+|p|^{3/2},\qquad
 \mathcal F(r;b,y)=r^{-2}\int_{Q_r(b,y)}f_{\mathrm{NS}}\,\mathrm{d}x\,\mathrm{d}t .
\end{equation}
Subtracting a spatial mean at most doubles the norm, so on the same cylinder $Y(r)\le \mathcal F^{1/3}+2\mathcal F^{2/3}$. Fix $\varepsilon_*>0$ so that $\mathcal F\le\varepsilon_*$ suffices to apply Lemma~\ref{lem:epsilon} and bound the left side of \eqref{eq:eps} by one. At any time with $\|u(t)\|_3\le A$,
\begin{equation}\label{eq:Fbounds}
 \|f_{\mathrm{NS}}\|_1\lesssim A^3,\qquad
 \|f_{\mathrm{NS}}\|_{3/2}\lesssim\|u\|_{9/2}^3\le A\|u\|_6^2 .
\end{equation}
For the first estimate use $\|p\|_{3/2}\lesssim\|u\|_3^2$. For the second,
\[
 \big\||p|^{3/2}\big\|_{3/2}=\|p\|_{9/4}^{3/2}\lesssim \|u\|_{9/2}^3
 \le\|u\|_3\|u\|_6^2,\qquad \frac{2}{9}=\frac{1}{3}\cdot\frac{1}{3}+\frac{2}{3}\cdot\frac{1}{6}.
\]
In the stopping argument we sum the integrals of $f_{\mathrm{NS}}$ over disjoint cylinders, using the first estimate only once at each time. In the selection of a regular time interval, the second estimate gains a factor $|B_r|^{1/3}\asymp r$ on restriction to a ball.

\subsection{Concentration before an arbitrary exceptional point}
For the remainder of this section and in Sections~\ref{sec:stop} and \ref{sec:propagation}, we assume that a classical solution on $[-2,0]$ satisfies the critical norm bound of Proposition~\ref{prop:mass}. We impose the pointwise condition $|u(0,0)|\ge2$ only when starting the search. Take $A$ above an absolute threshold which may be increased finitely many times. Set
\begin{equation}\label{eq:detector}
 h_0=A^{-5},\qquad
 \mathcal K(t,x)=|u(t,x)|+|\nabla u(t,x)|+|\omega(t,x)|+|\nabla\omega(t,x)|.
\end{equation}
Write $s=-t$ for reverse time. Call $(s,x)$ exceptional if $0\le s\le1$ and $\mathcal K(-s,x)>1$. This is a threshold in the current normalization. The solution is smooth at such a point.
\begin{lemma}[Vorticity concentration at every admissible time]\label{lem:back}
Let $(s_*,x_*)$ be any exceptional point. For each $h\in[h_0/4,h_0/2]$ one has
\begin{equation}\label{eq:back}
 \int_{B(x_*,A^{140}\sqrt h)}
       |\omega(-s_*-h,x)|^2\,\mathrm{d}x>A^{-120}h^{-1/2}.
\end{equation}
\end{lemma}

\begin{proof} We first prove a unit-scale estimate. We then rescale by $\sqrt h$ and argue by contradiction to obtain \eqref{eq:back}.
\step{Step 1. A unit-scale implication.}
The exceptional-point test uses the sum in \eqref{eq:detector}, so we estimate all four terms simultaneously. Consider a classical solution on $[-1,0]$ with $\sup_t\|u(t)\|_3\le\mathsf M$, where $\mathsf M$ is sufficiently large. Set $R_+=\mathsf M^{14}$ and $R_-=\mathsf M^5$. We claim that
\begin{equation}\label{eq:unit}
 \|\omega(-1)\|_{L^2(B_{R_+})}\le \mathsf M^{-6}\quad\Longrightarrow\quad
 \mathcal K(0,0)\le C\mathsf M^{-1}.
\end{equation}
The radii are determined by three inequalities. The cutoff error must satisfy $\mathsf M R_+^{-1/2}\le\mathsf M^{-6}$. Passing from $L^6$ to local $L^2$ calls for $R_-\mathsf M^{-6}\le\mathsf M^{-1}$, and the energy flux requires $R_-^{-1}\mathsf M^3\le\mathsf M^{-2}$. The choices of $R_\pm$ give equality in each.

\step{Step 2. From curl to local energy.}
Assume the hypothesis on the left of \eqref{eq:unit}. At time $-1$ take a cutoff $\chi$ supported in $B_{R_+}$ and equal to one on $B_{R_+/2}$ with $|\nabla\chi|\lesssim R_+^{-1}$. The div-curl identity and the Sobolev inequality of Appendix~\ref{app:harm}, with $\operatorname{div}u=0$, give
\[
\begin{aligned}
 \|u\|_{L^6(B_{R_+/2})}
 &\lesssim \|\nabla(\chi u)\|_2\lesssim \mathsf M^{-6}+R_+^{-1}\|u\|_{L^2(B_{R_+})}
 \lesssim \mathsf M^{-6}+\mathsf MR_+^{-1/2}\lesssim \mathsf M^{-6},\\
 \|u\|_{L^2(B_{2R_-})}
 &\lesssim R_-\|u\|_{L^6(B_{R_+/2})}\lesssim \mathsf M^{-1}.
\end{aligned}
\]
Here $\|u\|_{L^2(B_{R_+})}\lesssim R_+^{1/2}\mathsf M$ and $2R_-\le R_+/2$. Take another cutoff $0\le\phi\le1$ supported in $B_{2R_-}$, equal to one on $B_{R_-}$, with $|\nabla^j\phi|\lesssim R_-^{-j}$ for $j=1,2$. Testing \eqref{eq:NS} against $2\phi u$ yields
\[
 \frac{d}{dt}\int\phi |u|^2+2\int\phi|\nabla u|^2
 =\int |u|^2\Delta\phi+\int(|u|^2+2p)u\cdot\nabla\phi.
\]
At each time $\int_{B_{2R_-}}|u|^2\lesssim R_-\mathsf M^2$ and $\int|pu|\le\|p\|_{3/2}\|u\|_3\lesssim \mathsf M^3$. Integration from $-1$ to any $t\le0$ gives
\begin{equation}\label{eq:smallenergy}
 \sup_{-1\le t\le0}\int_{B_{R_-}}|u|^2+\int_{-1}^0\!\int_{B_{R_-}}|\nabla u|^2
 \lesssim \mathsf M^{-2}+R_-^{-1}(\mathsf M^2+\mathsf M^3)\lesssim \mathsf M^{-2}.
\end{equation}

\step{Step 3. The cubic integral and far-field pressure.}
The Sobolev inequality with a cutoff supported in $B_{R_-}$ gives 
$$
\|u\|_{L^6(B_{R_-/2})}\lesssim\|\nabla u\|_{L^2(B_{R_-})}+R_-^{-1}\|u\|_{L^2(B_{R_-})}.
$$
By \eqref{eq:smallenergy}, the right-hand side has $L^2(-1,0)$ norm in time at most $C\mathsf M^{-1}$. Using $\|u\|_3^3\le\|u\|_2^{3/2}\|u\|_6^{3/2}$ on $B_{R_-/2}$ followed by H\"{o}lder's inequality in time, we obtain
\[
\begin{aligned}
 \int_{-1}^0\!\int_{B_{R_-/2}} |u|^3\,\mathrm{d}x\,\mathrm{d}t
 &\le \int_{-1}^0\|u(t)\|_{L^2({B_{R_-/2}})}^{3/2}\|u(t)\|_{L^6({B_{R_-/2}})}^{3/2}\,\mathrm{d}t\\
 &\le \sup_{-1\le t\le0}\,\|u(t)\|_{L^2({B_{R_-/2}})}^{3/2}
 \left(\int_{-1}^0\|u(t)\|_{L^6({B_{R_-/2}})}^2\,\mathrm{d}t\right)^{3/4}
 \lesssim\mathsf M^{-3}.
\end{aligned}
\]
Split $u_i u_j$ into its parts inside and outside $B_{R_-/2}$ and write $p=p_{\mathrm{near}}+p_{\mathrm{far}}$ accordingly. The $L^{3/2}$ multiplier estimate in Appendix~\ref{app:harm} gives $\int_{Q_1}|p_{\mathrm{near}}|^{3/2}\lesssim \mathsf M^{-3}$. For $|x|<1$ and $|y|>R_-/2$ we have $|x-y|\ge |y|/2$. By \eqref{eq:kernel} and H\"{o}lder's inequality,
\[
 \sup_{x\in B_1}|p_{\mathrm{far}}(t,x)|
 \lesssim \mathsf M^2\big\||y|^{-3}\big\|_{L^3(|y|>R_-/2)}
 \lesssim \mathsf M^2 R_-^{-2}= \mathsf M^{-8}.
\]
Indeed, $\||y|^{-3}\|_{L^3(|y|>R_-/2)}^3=4\pi\int_{R_-/2}^\infty r^{-7}\,dr=O(R_-^{-6})$. Thus $|p_{\mathrm{far}}|^{3/2}$ contributes $O(\mathsf M^{-12})$ on $Q_1$.
Combining the velocity and pressure bounds gives $\mathcal F(1;0,0)\lesssim \mathsf M^{-3}$, whence $Y(1)\lesssim \mathsf M^{-1}$. Lemma~\ref{lem:epsilon} proves \eqref{eq:unit}.

\step{Step 4. Rescaling.}
Fix an admissible $h$. Set $u_h(t,x)=\sqrt h\,u(-s_*+ht,x_*+\sqrt h\,x)$ and scale the pressure by $h$. Since $s_*+h\le1+h_0/2\le2$, the transformed solution exists on $[-1,0]$. Its critical norm is at most $A$, so the larger bound $\mathsf M=A^{10}$ is admissible and $R_+=A^{140}$. Under $y=x_*+\sqrt h\,x$ we have $dy=h^{3/2}dx$ and $\omega_h(-1,x)=h\omega(-s_*-h,y)$. Consequently
\[
 \|\omega_h(-1)\|_{L^2(B_{R_+})}^2
 = h^{1/2}\int_{B(x_*,R_+\sqrt h)}|\omega(-s_*-h,y)|^2\,\mathrm{d}y .
\]
If \eqref{eq:back} fails, the right side is at most $A^{-120}=\mathsf M^{-12}$. By \eqref{eq:unit}, at $(-s_*,x_*)$ we obtain
\[
 \sqrt h\,|u|+h(|\nabla u|+|\omega|)+h^{3/2}|\nabla\omega|
 \le CA^{-10}.
\]
The largest loss in undoing the scaling is $h^{-3/2}$. This explains the choice $\mathsf M=A^{10}$, since $h^{-3/2}\mathsf M^{-1}\le8A^{15/2-10}=8A^{-5/2}$. Hence $\mathcal K(-s_*,x_*)\le8CA^{-5/2}<1$, contradicting the choice of the point.
\end{proof}
\smallbreak

TThe argument applies to each $h$ separately. For every physical time $t$ in the interval $I$ selected below, $h=-s_*-t$ lies in $[h_0/4,h_0/2]$. Thus \eqref{eq:back} holds at every such $t$ with this choice of $h$.
\smallbreak

\subsection{A short interval of regularity in the whole space}
\begin{lemma}[A regular time interval in the whole space]\label{lem:epoch}
For every $s_*\in[0,1]$ there is a closed interval $I\subset[-s_*-h_0/2,-s_*-h_0/4]$ with $|I|\asymp A^{-15}$ such that on $I\times\mathbb R^3$,
\begin{equation}\label{eq:epoch}
 |u|\lesssim A^{15/2},\qquad |\nabla u|+|\omega|\lesssim A^{15},
 \qquad|\nabla\omega|\lesssim A^{45/2}.
\end{equation}
\end{lemma}

\begin{proof}
Rescale about $(-s_*,0)$ using $2h_0$ as the time unit and $\sqrt{2h_0}$ as the length unit. Since $s_*+4h_0\le2$, the rescaled solution, again denoted by $(u,p)$, exists on $[-2,0]$ with critical norm at most $A$. To avoid any dependence on the initial kinetic energy, decompose the velocity into its free heat evolution and the remainder. Write $u_{\rm L}(t)=e^{(t+2)\Delta}u(-2)$ and $u_{\rm N}=u-u_{\rm L}$. The heat kernel $G(s,x)=(4\pi s)^{-3/2}\exp(-|x|^2/(4s))$ satisfies $\|G(s)\|_1=1$ and $\|G(s)\|_{6/5}=Cs^{-1/4}$. Thus Young's inequality gives
\[
 \|u_{\rm L}(t)\|_3\le A,\qquad \|u_{\rm L}(t)\|_6\lesssim A(t+2)^{-1/4}.
\]
Both $u_{\rm L}$ and $u_{\rm N}$ are divergence free. Testing the equation for $u_{\rm N}$ against $u_{\rm N}$ eliminates the pressure. With $(a\otimes b)_{ij}=a_i b_j$ and $(\nabla u)_{ij}=\partial_j u_i$ we have
\[
 \int\nabla u_{\rm N}:(u_{\rm N}\otimes b)
 =\tfrac12\int b\cdot\nabla|u_{\rm N}|^2=0,
 \qquad b\in\{u_{\rm L},u_{\rm N}\}.
\]
Spatial cutoffs and the Sobolev bounds on compact time intervals justify the integrations by parts. H\"{o}lder's inequality applied to the remaining term gives
\[
\begin{aligned}
 \tfrac12\frac{d}{dt}\|u_{\rm N}\|_2^2+\|\nabla u_{\rm N}\|_2^2
 &=\int\nabla u_{\rm N}:(u_{\rm L}\otimes u)\\
 &\le A\|\nabla u_{\rm N}\|_2\|u_{\rm L}\|_6
 \le \tfrac12\|\nabla u_{\rm N}\|_2^2+C A^2\|u_{\rm L}\|_6^2.
\end{aligned}
\]
Since $u_{\mathrm{N}}(-2)=0$ and $(t+2)^{-1/2}$ is integrable, the preceding estimate gives
\[
 \int_{-2}^0\|\nabla u_{\mathrm{N}}(t)\|_{2}^2\,\mathrm{d}t
 \lesssim A^2\int_{-2}^0\|u_{\mathrm{L}}(t)\|_{6}^2\,\mathrm{d}t
 \lesssim A^4\int_{-2}^0(t+2)^{-1/2}\,\mathrm{d}t\lesssim A^4.
\]
The Sobolev inequality now yields
\[
 \int_{-2}^0\|u(t)\|_6^2\,\mathrm{d}t
 \lesssim \int_{-2}^0\big(\|\nabla u_{\mathrm{N}}(t)\|_2^2+\|u_{\mathrm{L}}(t)\|_6^2\big)\,\mathrm{d}t
 \lesssim A^4.
\]
By \eqref{eq:Fbounds}, $\int_{-2}^0\|f_{\mathrm{NS}}(t)\|_{3/2}\,\mathrm{d}t\lesssim A^5$. Set $r=cA^{-5}$ with a small absolute $c>0$. The interval $[-1/4,-1/8]$ contains $\lfloor1/(8r^2)\rfloor\ge1/(16r^2)$ intervals of length $r^2$ with disjoint interiors. On one of them, say $[b-r^2,b]$, we have
\[
  \int_{b-r^2}^b\|f_{\mathrm{NS}}(t)\|_{3/2}\,\mathrm{d}t\lesssim r^2A^5 .
\]
The average involves a whole-space norm. Thus for the same $b$ and every $y$,
\[
 \mathcal F(r;b,y)
 \le r^{-2}|B_r|^{1/3}\int_{b-r^2}^b \|f_{\mathrm{NS}}(t)\|_{3/2}\,\mathrm{d}t
 \le C r A^5=Cc .
\]
Fix $c$ so that $Cc\le\varepsilon_*$. Applying \eqref{eq:eps} with center $y$ gives the bounds $r^{-1},r^{-2},r^{-3}$ at $y$ for $b-r^2/16<t<b$. Continuity gives both endpoints.
\smallbreak

Under the inverse change of time $t=-s_*+2h_0\theta$, the interval $[-1/4,-1/8]$ maps to $[-s_*-h_0/2,-s_*-h_0/4]$. The selected interval $I$ has length $2h_0r^2/16=(c^2/8)A^{-15}$. The three bounds become $(\sqrt{2h_0}\,r)^{-j}=(\sqrt2\,c)^{-j}A^{15j/2}$ for $j=1,2,3$, proving \eqref{eq:epoch}.
\end{proof}

\section{Polynomial-distance selection of regular slabs}\label{sec:stop}
The search is ordered by the first spatial coordinate. At step $k$ the current exceptional point satisfies $s^{(k)}\le kh_0$. We inspect the next slab up to reverse time $(k+1)h_0$. If the search stops, the slab remains regular for at least $h_0$ past $s^{(k)}$ in reverse time, covering the full concentration interval in Lemma~\ref{lem:back}. The width is fixed before the search begins.

\needspace{11\baselineskip}
\subsection{The one-sided stopping rule}
\begin{lemma}[Stopping point, regular slab and time margin]\label{lem:stop}
Let a classical solution on $[-2,0]$ satisfy 
\begin{align*}
\sup_{-2\le t\le0}\,\|u(t)\|_3\le A\, \text{ and } \, |u(0,0)|\ge2.
\end{align*}
There are absolute constants $C_0,A_0$ with the following property. Let $A\ge A_0$ and put $N=\lceil C_0 A^3\rceil$. For each prescribed $L\ge1$, there exist an exceptional point $(s_*,x_*)$ and an integer $0\le k<N$ such that
\begin{equation}\label{eq:stop}
\begin{gathered}
 S=(k+1)h_0,\qquad 0\le s_*\le S-h_0,\qquad S\le Nh_0\le1,\\
 4k\le x_{*,1}\le k(4+L),\qquad \mathcal K(-s_*,x_*)>1 ,
\end{gathered}
\end{equation}
and
\begin{equation}\label{eq:regular}
 \mathcal K(-s,x)\le1\qquad (0\le s\le S,\quad 4\le x_1-x_{*,1}\le 4+L).
\end{equation}
\end{lemma}

\begin{proof}
\textbf{Counting separated points.}
If $\mathcal F(1;-s,x)\le\varepsilon_*$ at a point with $0\le s\le1$, the top-face estimate in Lemma~\ref{lem:epsilon} gives $\mathcal K(-s,x)\le1$. Thus each exceptional point accounts for more than $\varepsilon_*$ units of the integral over its unit cylinder. If $m$ such points have first coordinates separated pairwise by at least $4$, their unit spatial balls are disjoint. Even when their time intervals overlap,
\begin{equation}\label{eq:packing}
 m\varepsilon_*<
 \sum_{i=1}^m\int_{Q_1(-s_i,x_i)}f_{\mathrm{NS}}
 \le\int_{-2}^0\|f_{\mathrm{NS}}(t)\|_1\,\mathrm{d}t\le2CA^3 .
\end{equation}
Choose $C_0\ge2C/\varepsilon_*$. Then $m\le N$. Since $Nh_0\le(C_0+1)A^{-2}$, we may ensure $(N+1)h_0\le1$ in advance with a threshold independent of $L$.
\smallbreak

\textbf{Recursive choice.}
Start at $P^{(0)}=(0,0)$, which is exceptional since $|u(0,0)|\ge2$. Write $P^{(k)}=(s^{(k)},x^{(k)})$. Given $s^{(k)}\le kh_0$, inspect the set
\[
 \mathcal R_k=[0,(k+1)h_0]\times
 \big\{x:4\le x_1-x_1^{(k)}\le4+L\big\}.
\]
If $\mathcal R_k$ contains a point with $\mathcal K(-s,x)>1$, choose any such point as $P^{(k+1)}$. Then $s^{(k+1)}\le(k+1)h_0$ and
\[
 4\le x_1^{(k+1)}-x_1^{(k)}\le4+L .
\]
If the search produced $N+1$ points, including the starting point, they would all lie in the time range of \eqref{eq:packing}, with their first coordinates separated pairwise by at least $4$. This contradicts the count above, so the search stops after $k<N$ moves. Set $P_*=P^{(k)}=(s_*,x_*)$ and $S=(k+1)h_0$. Summing the increments gives \eqref{eq:stop}. At the first unsuccessful search, $\mathcal K(-s,x)\le1$ throughout $\mathcal R_k$, including its boundary. This is \eqref{eq:regular}.
\end{proof}
\smallbreak

The times $s^{(k)}$ need not be monotone. With a fixed search horizon $S$ the last point could satisfy $s_*=S$. Increasing the horizon at each step instead gives $s_*+h_0\le S$, even when the search stops at the initial point.
\smallbreak

\subsection{Fixing the width before selecting points}
For the argument through Section~\ref{sec:mass}, we apply Lemma~\ref{lem:stop} with the following parameters fixed before the search
\begin{equation}\label{eq:geom}
 d=A^{D_0+150},\qquad L=A^{F_0},\qquad
 L A^{-D_0}=A^{25}d.
\end{equation}
Enlarging $L$ after the choice could include another exceptional point. For the parameters in \eqref{eq:geom}, the bounds in \eqref{eq:space-budget} will show that the left cutoff layers never reach the target ball and that the longitudinal weight remains sufficiently strong as the right endpoint moves inward. We have
\begin{equation}\label{eq:stop-summary}
 \begin{aligned}
 x_{*,1}+4+L&\le N(4+L)\lesssim A^3 L,\\
 h_0\le S&\le (C_0+1)A^{-2},\\
 S-(s_*+h_0/2)&\ge h_0/2 .
 \end{aligned}
\end{equation}
Write $x_*'=(x_{*,2},x_{*,3})$. Translation of the transverse weight by $x_*'$ preserves its integral, irrespective of $|x_*'|$. Lemmas~\ref{lem:back} and \ref{lem:epoch} now give concentration at every reverse time in $[s_*+h_0/4,s_*+h_0/2]\subset[0,S]$ and a closed interval $I$ of whole-space regularity in the corresponding physical time window.

\section{Quantitative Carleman estimates on slabs of finite width}\label{sec:weights}
The estimates in this section are linear and independent of the Navier--Stokes equations. Write
\[
 \mathcal L=\partial_s+\Delta_y,\qquad
 W[w]=|w|^2+|\nabla w|^2,\qquad y\in\mathbb R^3 .
\]
We work with real vector fields. Inner products are in $L^2_y$ at fixed $s$, and $\nabla$ acts on all spatial variables unless a subscript indicates otherwise.
The decreasing Gaussian compares two time ranges near one spatial center. The increasing weight separates an interior integral from the errors in two longitudinal cutoff layers. We use the weighted energy identity underlying \cite{ESS1} and \cite[Lemma~4.1]{T}. The coordinate splitting in \cite[Proposition~9]{Pa} allows one longitudinal variable, but the transverse radius there is finite and the conclusion bounds an unweighted interior integral. In Proposition~\ref{prop:slab}, a longitudinally weighted trace and a uniform transverse slice bound control a weighted space-time integral on a narrower slab with full transverse cross section. The slope comparison in \eqref{eq:iter-comparison} makes this estimate suitable for iteration.

\subsection{Conjugation and the transverse limit}
\begin{lemma}[Conjugation identity]
\label{lem:conj}
Let $V$ be smooth with spatial support in a fixed compact set. Let $g$ be a real polynomial of degree at most two in $y$ with coefficients depending smoothly on $s$. Set
\[
\begin{aligned}
 f&=e^{g/2}V,\qquad P_g=\nabla g,\qquad q_g=\tfrac12 g_s-\tfrac14|P_g|^2,\\
 F_g&=g_s-\Delta g-|P_g|^2,\qquad
 D_g=\partial_s-P_g\cdot\nabla-\tfrac12\Delta g,\qquad A_g=-\Delta+q_g .
\end{aligned}
\]
Then the energy
\[
 E_g=(A_g f,f)=\int e^g\bigl(|\nabla V|^2+\tfrac12 F_g|V|^2\bigr)\,\mathrm{d}y
\]
satisfies
\[
 E_g'=([D_g,A_g]f,f)+\tfrac12\|(D_g+A_g)f\|_2^2
                 -\tfrac12\|e^{g/2}\mathcal L V\|_2^2 ,
\]
where the commutator has the two representations
\[
\begin{aligned}
 ([D_g,A_g]f,f)
  &=\int \bigl(2g_{ij}\partial_i f\cdot\partial_j f+
       (\partial_s q_g-P_g\cdot\nabla q_g)|f|^2\bigr)\,\mathrm{d}y\\
  &=\int e^g\bigl(2g_{ij}\partial_i V\cdot\partial_j V+
       \tfrac12(\mathcal L F_g)|V|^2\bigr)\,\mathrm{d}y .
\end{aligned}
\]
\end{lemma}

\begin{proof}
Substitution of $V=e^{-g/2}f$ in the time derivative and the Laplacian gives
\[
\begin{aligned}
 e^{g/2}\partial_sV&=\partial_s f-\tfrac12g_sf,\\
 e^{g/2}\Delta V&=\Delta f-P_g\cdot\nabla f+
   \big(\tfrac14|P_g|^2-\tfrac12\Delta g\big)f.
\end{aligned}
\]
At a fixed time and for compactly supported test fields $\phi,\psi$,
\[
 (-P_g\cdot\nabla\phi,\psi)
   =(\phi,P_g\cdot\nabla\psi)+(\phi,(\Delta g)\psi).
\]
The product rule gives $e^{g/2}\mathcal LV=(D_g-A_g)f$. Symmetry of $A_g$ and skew-symmetry of $D_g-\partial_s$ yield
\[
 E_g'=(D_g(A_g f),f)+(A_g f,D_g f)=([D_g,A_g]f,f)+2(A_g f,D_g f).
\]
Writing the last term as $\tfrac12\|(D_g+A_g)f\|_2^2-\tfrac12\|(D_g-A_g)f\|_2^2$ proves the energy identity.
We use $(\nabla V)_{ij}=\partial_jV_i$, $g_{ij}=\partial_i\partial_jg$ and $[D_g,A_g]=D_gA_g-A_gD_g$. With this convention,
\[
 [-P_g\cdot\nabla,-\Delta]f
 =-(\Delta P_g)\cdot\nabla f-2(\partial_iP_{g,j})\partial_{ij} f .
\]
Since the Hessian $G_g=(g_{ij})$ is spatially constant,
\[
 [D_g,A_g]=-2g_{ij}\partial_i\partial_j+\partial_s q_g-P_g\cdot\nabla q_g .
\]
Integrating by parts yields the first representation of the commutator. To obtain the second, substitute $\nabla f=e^{g/2}(\nabla V+V\otimes P_g/2)$.
In the energy the cross term integrates to $-\tfrac12\int e^g(\Delta g+|P_g|^2)|V|^2\,\mathrm{d}y$, leaving the potential $F_g/2$.
In the commutator the cross term integrates to
\[
 \int e^g(G_g P_g)\cdot\nabla |V|^2\,\mathrm{d}y
   =-\int e^g\bigl(|G_g|^2+P_g\cdot G_g P_g\bigr)|V|^2\,\mathrm{d}y .
\]
Since $P_g=\nabla g$ and $G_g=\nabla^2 g$, we have
\[
 \nabla q_g=\tfrac12\partial_sP_g-\tfrac12G_gP_g,\qquad
 \partial_s q_g=\tfrac12g_{ss}-\tfrac12P_g\cdot\partial_sP_g .
\]
Substituting these derivatives cancels the terms in $P_g\cdot G_gP_g$. The coefficient of $e^g|V|^2$ is
\[
\begin{aligned}
 \partial_s q_g-P_g\cdot\nabla q_g-|G_g|^2-\tfrac12 P_g\cdot G_g P_g
 &=\tfrac12 g_{ss}-P_g\cdot\partial_s P_g-|G_g|^2\\
 &=\tfrac12\mathcal L F_g ,
\end{aligned}
\]
since $\Delta^2g=0$ and $\Delta|P_g|^2=2|G_g|^2$.
\end{proof}
\smallbreak

Consequently, for any smooth nonnegative time multiplier $\vartheta$ and $s_1<s_2$,
\begin{align*}
 [\vartheta E_g]_{s_1}^{s_2}
 &\ge\int_{s_1}^{s_2}\left\{\vartheta([D_g,A_g]f,f)+\vartheta'E_g
    -\tfrac12\vartheta\|e^{g/2}\mathcal LV\|_2^2\right\}\,\mathrm{d}s.
\end{align*}
This inequality discards only the nonnegative square involving $(D_g+A_g)f$. For the Gaussian we express $E_g$ as a quadratic form in $V$ to use the sign of $F_g$. For the increasing weight we keep $f$ to absorb the conjugated lower-order terms.
\smallbreak

\textbf{Application on transversely unbounded domains.}
Write $y=(X,\xi)\in\mathbb R^m\times\mathbb R^{3-m}$ for $m=1,3$, interpreting integration over $\mathbb R^0$ as evaluation at its sole point. When $m=1$, the weights below are independent of $\xi$ and $V$ has uniformly compact support only in $X$. Choose $\chi\in C_c^\infty(\mathbb R^2)$ equal to $1$ on the unit disk, and set $\chi_n(\xi)=\chi(\xi/n)$. Apply the preceding integrated inequality to $\chi_n V$ after dropping the nonnegative square. For the fields used below, including those in Lemma~\ref{lem:half},
\[
 \sup_{s,X}\int_{\mathbb R^2}\bigl(W[V]+|\mathcal LV|^2\bigr)\,\mathrm{d}\xi<\infty,
\]
by the slice bound, the differential inequality and the product rule. In particular, in space-time $L^2$, we have
\[
 [\mathcal L,\chi_n]V
   =2n^{-1}(\nabla\chi)(\xi/n)\cdot\nabla_\xi V
       +n^{-2}(\Delta\chi)(\xi/n)V,
\]
and then
\[
 \|[\big]{[\mathcal L,\chi_n]V}\|_{L^2_{s,y}}
 \le \frac{C}{n}\|\nabla_\xi V\|_{L^2_{s,y}}
   +\frac{C}{n^2}\|V\|_{L^2_{s,y}}\longrightarrow0 .
\]
Fix the weight parameters. On the compact longitudinal support, all weight factors and their coefficients are bounded. The commutator estimate gives $\mathcal L(\chi_n V)\to\mathcal LV$ in space-time $L^2$, while $\chi_n V\to V$ in $L^2_s H^1_y$. At either endpoint $s_i$ the slice bound gives $V(s_i),\nabla V(s_i)\in L^2_y$ separately. In particular,
\[
 \|(\chi_n-1)V(s_i)\|_{H^1_y}
 \le \|(\chi_n-1)V(s_i)\|_{L^2_y}+\|(\chi_n-1)\nabla V(s_i)\|_{L^2_y}
       +\frac{C}{n}\|V(s_i)\|_{L^2_y}\longrightarrow0.
\]
Thus both endpoint energies converge. No limit is taken in the discarded square, so no $L^2$ bound on the second transverse derivatives is needed. On the full cross section, all inequalities for $(\vartheta E_g)'$ below refer to their integrated forms. We first pass to the limit $n\to\infty$ with fixed parameters, then derive estimates uniform in $r,\sigma$ or $a,b_\pm$.

\subsection{A Gaussian estimate in one or three weighted coordinates}
Write $y=(X,\xi)$. We will use $m=3$ for spatial transfer during the regular epoch and $m=1$ to average over longitudinal centers in a slab. Both versions retain the gradient.
\begin{lemma}[Decreasing Gaussian weight]
\label{lem:gauss}
Let $m\in\{1,3\}$, $r\ge100$ and $0<\sigma\le1$. Let $w$ be smooth on $0\le s\le100$, $|X|<r$, $\xi\in\mathbb R^{3-m}$ and satisfy
\[
 |\mathcal Lw|\le10^{-3}(|w|+|\nabla w|),\qquad
 \sup_{s,X}\int_{\mathbb R^{3-m}}W[w]\,\mathrm{d}\xi\le M_{\perp}^2 .
\]
Then, for an absolute constant $C$,
\begin{equation}\label{eq:gauss}
\begin{aligned}
 &\int_1^2\int_{|X|<r/2}e^{-|X|^2/(4s)}W[w]\,\mathrm{d}y\,\mathrm{d}s\\
 &\qquad\le CM_{\perp}^2e^{-r^2/800}
       +Ce^{r^2\log(e/\sigma)}
          \int_{|X|<r}e^{-|X|^2/(4\sigma)}|w(0,y)|^2\,\mathrm{d}y .
\end{aligned}
\end{equation}
\end{lemma}

\begin{proof}
Put $z=s+\sigma$, $Z=100+\sigma$, $\alpha=r^2/400\ge25$, and choose
\[
 g=-\frac{|X|^2}{4z}-\frac m2\log z-\alpha\log(z/Z)+\frac{\alpha z}{Z},
 \qquad \vartheta=z+\frac{z^2}{Z}.
\]
The time-dependent terms are chosen so that the spatial terms in $F_g$ cancel. Since $z'=1$,
\[
 g_s=\frac{|X|^2}{4z^2}-\frac m{2z}-\frac\alpha z+\frac\alpha Z,
 \quad \Delta g=-\frac m{2z},\quad |\nabla g|^2=\frac{|X|^2}{4z^2}.
\]
Take $V=\psi(X/r)w$ with $0\le\psi\le1$ smooth, supported compactly in the unit ball and equal to $1$ on the ball of radius $1/2$. We have $\nabla_X^2g=-(2z)^{-1}\mathrm{Id}_m$ and
\[
 F_g=\frac{\alpha}{Z}-\frac{\alpha}{z},\qquad
 \vartheta'-\frac{\vartheta}{z}=\frac zZ,\qquad \frac{\vartheta'F_g+\vartheta\mathcal LF_g}{2}
 =\frac{\alpha z}{Z^2}.
\]
For the last equality differentiate $\vartheta F_g=\alpha(z^2/Z^2-1)$ and use $\mathcal LF_g=\partial_sF_g$.
Substitution into the second representation in Lemma \ref{lem:conj} gives
\[
 (\vartheta E_g)'\ge\int e^g\left(
 \frac zZ|\nabla_X V|^2+\vartheta'|\nabla_\xi V|^2+
 \frac{\alpha z}{Z^2}|V|^2-\frac{\vartheta}{2}|\mathcal LV|^2\right)\,\mathrm{d}y .
\]
On $|X|<r/2$ we have $V=w$, $\vartheta\le2z$, $\vartheta'\ge1$ and $z\le Z\le101$. Thus $\tfrac12\vartheta|\mathcal Lw|^2\le 2\cdot10^{-6}zW[w]$. Each positive coefficient is at least $z\min\{1/101,25/101^2\}$. The expression in parentheses is bounded below by
\[
 z\bigl(\min\{1/101,25/101^2\}-2\cdot10^{-6}\bigr)W[w]
 \ge 10^{-3}zW[w].
\]

\textbf{Lateral cutoff.}
In the layer $r/2\le|X|<r$, the first and second cutoff derivatives are $O(r^{-1})$ and $O(r^{-2})$. The product rule gives $\int|\mathcal LV|^2\,\mathrm{d}\xi\le CM_\perp^2$. For $\nu=\alpha+m/2\le2\alpha$, the maximum of $z^{-\nu}e^{-r^2/(16z)}$ over $z>0$ occurs at $z=r^2/(16\nu)$. In this layer,
\[
 e^g\le e^\alpha Z^\alpha\left(\frac{16\nu}{er^2}\right)^\nu
      \le \left(\frac{32\alpha Z}{r^2}\right)^\alpha ,
\]
since $16\nu/(er^2)\le32/(400e)<1$. The absolute space-time contribution of the negative term in this layer is thus at most $CM_{\perp}^2r^m(32\alpha Z/r^2)^\alpha$.
\smallbreak

\textbf{Endpoint terms.} Denote the initial integral on the right of \eqref{eq:gauss} by $I_\sigma$. At the upper endpoint $F_g(100)=0$, so only the gradient term remains. At the lower endpoint discard the nonpositive gradient contribution to $-\vartheta(0)E_g(0)$ and use $\vartheta(0)\le2\sigma$ and $|F_g(0)|\le\alpha/\sigma$. This gives
\[
 (\vartheta E_g)(100)\le CM_{\perp}^2r^m e^\alpha,\qquad
 -(\vartheta E_g)(0)\le C\alpha\sigma^{-m/2}(eZ/\sigma)^\alpha I_\sigma .
\]
For $1\le s\le2$, we have $1\le z\le3$, so $e^g\ge3^{-m/2}(Z/3)^\alpha e^{-|X|^2/(4s)}$. Integrate the bound on $(\vartheta E_g)'$ from $0$ to $100$ and divide by $(Z/3)^\alpha$. The layer and the upper endpoint together contribute at most
\[
 CM_{\perp}^2r^m\left((96/400)^\alpha+(3e/Z)^\alpha\right)
   \le CM_{\perp}^2e^{-r^2/800},
\]
since $3e/Z<96/400<e^{-1}$ and
\[
 r^m e^{-\alpha}=(r^m e^{-r^2/800})e^{-r^2/800}\le C e^{-r^2/800}
 \qquad (m=1,3).
\] For the initial term, $\log\alpha\le\alpha$, $\log(3e)<3$ and $m/2\le\alpha$ give
\[
 \log\!\left(\alpha\sigma^{-m/2}(3e/\sigma)^\alpha\right)
 \le4\alpha+2\alpha\log(1/\sigma)\le r^2\log(e/\sigma) .
\]
This proves \eqref{eq:gauss}. The explicit factor $\exp(r^2\log(e/\sigma))$ allows us to choose $K$ and $\sigma$ numerically in the proof of Lemma~\ref{lem:target}.
\end{proof}

\subsection{One step across a slab of finite width}
The longitudinal parameters $b_+$ and $b_-$ determine the input and output weights, respectively. Their ratio and the fraction of time covered by one step are fixed, independently of the slab width.

\begin{proposition}[A one-step estimate on a slab of finite width]
\label{prop:slab}
Write $y=(x,\xi)\in\mathbb R\times\mathbb R^2$ and take
\[
 \delta=2^{-40},\qquad \eta=2^{-32},\qquad a\ge10,\qquad b_-=\eta b_+\ge100a .
\]
Suppose $v$ is smooth on $0\le s\le1$, $a/2<x<2b_+$, $\xi\in\mathbb R^2$ and satisfies
\[
 |\mathcal Lv|\le10(|v|+|\nabla v|),\qquad
 \sup_{s,x}\int_{\mathbb R^2}W[v]\,\mathrm{d}\xi\le128,\qquad
 \int_{a/2<x<2b_+}e^{b_+x}|v(0,y)|^2\,\mathrm{d}y\le1 .
\]
Without any lateral boundary conditions, one has
\begin{equation}\label{eq:slab}
 \int_0^{\delta/4}\int_{32a<x<b_-/2}e^{b_-x/16}W[v]\,\mathrm{d}y\,\mathrm{d}s\le C e^{-ab_-},
\end{equation}
where $C$ is independent of $a,b_-,b_+$.
\end{proposition}

This includes systems $\mathcal Lv=B_1(s,y)\nabla v+B_0(s,y)v$ with $\|B_1(s,y)\|_{\rm op},\|B_0(s,y)\|_{\rm op}\le10$. No coefficient derivatives enter the estimate.
\smallbreak

\begin{proof}
\textbf{Step 1. Averaging over longitudinal centers.}
Let $R_{\mathrm G}=2^{14}$ and $\kappa=10^4$. We first pass from the linear exponent in the initial weight to a quadratic exponent independent of $b_+$. For $3a/4<z<5b_-/4$ and $0<t\le\delta$, the slice bound gives
\[
 \mathcal G_t(z):=t^{-1/2}\int_t^{2t}\int_{|x-z|<\sqrt t}W[v]\,\mathrm{d}y\,\mathrm{d}s\le256t .
\]
Apply Lemma \ref{lem:gauss} with $m=1$, $r=R_{\mathrm G}z$, $\sigma=1$ to the field
\[
 w(\theta,X,\Xi)=v(t\theta,z+\sqrt t\,X,\sqrt t\,\Xi).
\]
Indeed, $100t\le1$ and $R_{\mathrm G}\sqrt t\le1/64$, so $|X|<R_{\mathrm G}z$ implies $a/2<0.9z\le x\le1.1z<2b_+$. The rescaled differential inequality is
\[
 |(\partial_\theta+\Delta_{X,\Xi})w|
 \le10t|w|+10\sqrt t\,|\nabla_{X,\Xi}w|
 \le10^{-3}(|w|+|\nabla_{X,\Xi}w|).
\]
Under $s=t\theta$, $x=z+\sqrt t\,X$ and $\xi=\sqrt t\,\Xi$, the transverse, spatial and space-time measures satisfy
\[
 \mathrm{d}\Xi=t^{-1}\,\mathrm{d}\xi,\qquad
 \mathrm{d}X\,\mathrm{d}\Xi=t^{-3/2}\,\mathrm{d}y,\qquad
 \mathrm{d}\theta\,\mathrm{d}X\,\mathrm{d}\Xi=t^{-5/2}\,\mathrm{d}s\,\mathrm{d}y .
\]
Since $0<t\le1$, we have $tW[v]\le W[w]=|v|^2+t|\nabla v|^2\le W[v]$ at corresponding points. The upper bound gives $M_\perp^2=128/t$ as an admissible choice. Restricting the left side of \eqref{eq:gauss} to $|X|<1$ gives the lower bound
\[
 e^{-1/4}t^{-5/2}\int_t^{2t}\int_{|x-z|<\sqrt t}
             (|v|^2+t|\nabla v|^2)\,\mathrm{d}y\,\mathrm{d}s\ge e^{-1/4}t^{-1}\mathcal G_t(z).
\]
At $\theta=0$ we have $e^{-X^2/4}\le1\le e^{b_+x-0.9b_+z}$, so the initial integral is at most $t^{-3/2}e^{-0.9b_+z}$. Multiplying by $t$ cancels the loss $t^{-1}$ in the slice bound and leaves
\[
 \mathcal G_t(z)\le Ce^{-R_{\mathrm G}^2z^2/800}+Ct^{-1/2}e^{R_{\mathrm G}^2z^2-0.9b_+z}.
\]
The bound above is not integrable against $\mathrm{d}t/t$ at zero. Combining it with $\mathcal G_t(z)\le256t$ gives
\[
 \mathcal G_t(z)\le
 C t^{1/2} e^{-R_{\mathrm G}^2z^2/1600}
 +C t^{1/4}e^{R_{\mathrm G}^2z^2/2-0.45 b_+z}.
\]
After multiplication by $e^{4\kappa z^2}$ the exponents satisfy 
\[ \begin{aligned}
 (4\kappa-R_{\mathrm G}^2/1600)z^2&\le-z^2,\\
 (4\kappa+R_{\mathrm G}^2/2)z^2-0.45b_+z
 &\le\left((4\kappa+R_{\mathrm G}^2/2)\tfrac54\eta-0.45\right)b_+z
 \le -b_+z/4 .
 \end{aligned}
 \]
Here $R_{\mathrm G}^2/1600>4\kappa+1$, $z<5\eta b_+/4$ and $(4\kappa+R_{\mathrm G}^2/2)5\eta/4<1/10$. It follows that
\[
 e^{4\kappa z^2}\mathcal G_t(z)
 \le Ct^{1/2}e^{-z^2}+Ct^{1/4}e^{-b_+z/4}.
\]
The two time integrals are $\int_0^\delta t^{1/2}\,\mathrm{d}t/t=2\sqrt\delta$ and $\int_0^\delta t^{1/4}\,\mathrm{d}t/t=4\delta^{1/4}$. Both spatial decay factors have uniformly bounded integrals on the positive half-line.
Integrate with respect to $\mathrm{d}z\,\mathrm{d}t/t$. Since $b_+\ge1$, the right-hand side has a uniform integral bound. On the left apply Tonelli's theorem. For each $a<x<b_-$ and $0<s\le\delta$, retain only $s/2<t<s$ and $|z-x|<\sqrt t$. Since $\sqrt\delta\le a/4$, all such $z$ lie in the integration range and satisfy $z\ge3x/4$, hence $4z^2\ge2x^2$. Thus
\[
\begin{aligned}
 C&\ge\int_0^\delta\int_{3a/4}^{5b_-/4}e^{4\kappa z^2}\mathcal G_t(z)\,\mathrm{d}z\,\frac{dt}{t}\\
  &\ge 2\log 2\int_0^\delta\int_{a<x<b_-}e^{2\kappa x^2}W[v]\,\mathrm{d}y\,\mathrm{d}s
      =:(2\log 2)\mathcal I ,
\end{aligned}
\]
where $2\log 2=\int_{s/2}^s t^{-1/2}(2\sqrt t)\,\mathrm{d}t/t$.
\smallbreak

\textbf{Step 2. A growing longitudinal weight.}
Averaging the spatial integral over $[\delta/2,\delta]$ selects a single time $s_{\mathrm m}$ in that interval for the entire slab, with
\[
 \int_{a<x<b_-}e^{2\kappa x^2}W[v](s_{\mathrm m},y)\,\mathrm{d}y\le2\mathcal I/\delta .
\]
For $0\le s\le s_{\mathrm m}$ set
\[
 \beta=\frac{b_-}{2\delta},\qquad g=\beta(s_{\mathrm m}-s)x+\kappa x^2,\qquad
 \vartheta=e^{\gamma s},\qquad \pi_g=g_x=\beta(s_{\mathrm m}-s)+2\kappa x .
\]
Thus $P_g=(\pi_g,0,0)$. Take $V=\psi(x)v$ with $0\le\psi\le1$ supported compactly in $(a,b_-)$ and equal to $1$ on $[2a,b_-/2]$. Construct $\psi$ as the product of two fixed smooth cutoffs dilated by $a$ and $b_-/2$. The first two derivatives are then uniformly bounded. As before, put $f=e^{g/2}V$. We have
\[
 q_g=-\tfrac12\beta x-\tfrac14 \pi_g^2,\qquad
 \partial_s q_g=\tfrac12\beta \pi_g,\qquad
 \partial_x q_g=-\tfrac12\beta-\kappa \pi_g,
\]
so $\partial_s q_g-\pi_g\partial_x q_g=\beta\pi_g+\kappa\pi_g^2$. For any $\gamma>0$ the potential in the first commutator formula of Lemma~\ref{lem:conj} gains the term $\gamma q_g$ from $\vartheta'E_g$ after division by $\vartheta$. The gradient and potential terms together are
\[
 4\kappa|f_x|^2+\gamma|\nabla f|^2+
 \big[(\kappa-\gamma/4)\pi_g^2+\beta(\pi_g-\gamma x/2)\big]|f|^2 .
\]
We record the dependence on $\gamma$ and $\kappa$ for use in Lemma~\ref{lem:half}. Here take $\gamma=1000$ to obtain
\begin{equation}\label{eq:grow}
\begin{aligned}
 (\vartheta E_g)' \ge \vartheta\int\bigl[&4\kappa|f_x|^2+1000|\nabla f|^2
              -\tfrac12e^g|\mathcal LV|^2\\
              &+\bigl((\kappa-250)\pi_g^2+\beta(\pi_g-500x)\bigr)|f|^2\bigr]\,\mathrm{d}y .
\end{aligned}
\end{equation}
The term $1000|\nabla f|^2$ from $\vartheta'E_g$ also controls the transverse derivatives. On the support, $\pi_g\ge2\kappa x>2$ and $\beta(\pi_g-500x)\ge0$. In the interior $2a<x<b_-/2$, $V=v$ and $e^{g/2}\nabla v=\nabla f-f\otimes P_g/2$. Using $1+\pi_g/2\le\pi_g$ and $1+\pi_g^2/2\le\pi_g^2$ gives
\[
\begin{aligned}
 \tfrac12 e^g|\mathcal LV|^2
 &\le50\bigl(|\nabla f|+(1+\pi_g/2)|f|\bigr)^2
      \le100\bigl(|\nabla f|^2+\pi_g^2|f|^2\bigr),\\
 e^g W[v]&\le2|\nabla f|^2+(1+\pi_g^2/2)|f|^2
      \le2|\nabla f|^2+\pi_g^2|f|^2 .
\end{aligned}
\]
After absorption the remaining terms dominate $900|\nabla f|^2+(\kappa-350)\pi_g^2|f|^2\ge e^gW[v]$.
\smallbreak

\textbf{Step 3. Errors in the two cutoff layers.}
By the product rule, $\mathcal L(\psi v)=\psi\mathcal Lv+2\psi'v_x+\psi''v$. Thus $|\mathcal LV|^2\le CW[v]$ on both transition layers. All other terms in the integrand of \eqref{eq:grow} are nonnegative there. Since $\beta(s_{\mathrm m}-s)\le b_-/2$,
\[
 g\le
 \begin{cases}
 ab_-+\kappa x^2,&a<x<2a,\\
 (\kappa+1)x^2,&b_-/2<x<b_-.
 \end{cases}
\]
On the left $(b_-/2)x\le ab_-$ because $x<2a$. On the right $(b_-/2)x\le x^2$ because $x>b_-/2$. The respective errors are bounded by $Ce^{ab_-}\mathcal I$ and $C\mathcal I$, which explains the preceding estimate of $\mathcal I$.
Using $1\le \vartheta\le e^{1000\delta}$ and the definition of $\mathcal I$, we obtain upon integration
\[
 \int_0^{s_{\mathrm m}}\int_{2a<x<b_-/2}e^g W[v]\,\mathrm{d}y\,\mathrm{d}s
 \le \vartheta(s_{\mathrm m})E_g(s_{\mathrm m})-E_g(0)+Ce^{ab_-}\mathcal I .
\]

\textbf{Step 4. Endpoint energies and the retained weight.}
At $s=s_{\mathrm m}$, $q_g<0$ and $\pi_g=2\kappa x$. The choice of $s_{\mathrm m}$ and $(1+x^2)e^{\kappa x^2}\le Ce^{2\kappa x^2}$ yield
\[
 \vartheta(s_{\mathrm m})E_g(s_{\mathrm m})\le \vartheta(s_{\mathrm m})\int|\nabla f(s_{\mathrm m})|^2\,\mathrm{d}y
 \le C\int_{a<x<b_-}(1+x^2)e^{\kappa x^2}W[v](s_{\mathrm m},y)\,\mathrm{d}y
 \le C\mathcal I/\delta .
\]
At $s=0$, the bounds $\beta s_{\mathrm m}\le b_-/2$, and $a<x<b_-$ give
\[
 |q_g(0)|\le
 \left(\frac{1}{4\delta}+\frac{(1/2+2\kappa)^2}{4}\right)b_-^2,\qquad
 g(0)\le(\kappa+1)b_-x\le b_+x/2 ,
\]
where the last step uses $(\kappa+1)\eta<1/2$. Discarding the nonpositive gradient term in $-E_g(0)$ yields
\[
 -E_g(0)\le \int |q_g(0)|\,|f(0)|^2\,\mathrm{d}y
 \le Cb_-^2e^{-b_+a/2}\int_{a<x<b_-}e^{b_+x}|v(0,y)|^2\,\mathrm{d}y\le C .
\]
Here $b_-^2e^{-b_+a/2}\le b_+^2e^{-5b_+}$. All constants depend only on the fixed numbers $\delta,\eta,R_{\mathrm G},\kappa$, the fixed cutoff profiles and numerical constants. For $0\le s\le\delta/4$, the bound $s_{\mathrm m}-s\ge\delta/4$ gives $g\ge b_-x/8$. Consequently,
\[
 \int_0^{\delta/4}\int_{2a<x<b_-/2}e^{b_-x/8}W[v]\,\mathrm{d}y\,\mathrm{d}s\le Ce^{ab_-}.
\]
On $x\ge32a$ we have $e^{b_-x/16}\le e^{-2ab_-}e^{b_-x/8}$. Multiplying the last bound by $e^{-2ab_-}$ leaves $Ce^{-ab_-}$, which proves \eqref{eq:slab}.
\end{proof}
\smallbreak

\textbf{Homogeneous form.}
The slice bound $128$ and the trace bound $1$ in the hypotheses of Proposition~\ref{prop:slab} are normalization constants. Set
\[
 M_v^2=\frac1{128}\sup_{s,x}\int_{\mathbb R^2} W[v]\,\mathrm{d}\xi
       +\int_{a/2<x<2b_+} e^{b_+x}|v(0,y)|^2\,\mathrm{d}y .
\]
For $0<M_v<\infty$, application of Proposition~\ref{prop:slab} to $v/M_v$ gives \eqref{eq:slab} with right-hand side $CM_v^2e^{-ab_-}$. If $M_v=0$ the field vanishes. The first term accounts for the possible influence of uncontrolled lateral data.
\smallbreak

\textbf{The role of the lateral boundary.}
Even when the initial trace vanishes, the interior integral in \eqref{eq:slab} can be positive. On the same slab, for $0<s\le1$ consider
\[
 v(s,x,\xi)=s^{-1/2}\exp\!\left(\frac{(x+3b_+\mathrm{i})^2}{4s}\right)
             \frac{1}{4\pi(2-s)}\exp\!\left(-\frac{|\xi|^2}{4(2-s)}\right).
\]
Here $\mathrm i^2=-1$. Take the real and imaginary parts as two components. For $Z=x+3b_+\mathrm i$, the first factor $F$ satisfies $F_s/F=-1/(2s)-Z^2/(4s^2)=-F_{xx}/F$. The second factor is the two-dimensional heat kernel at time $2-s$. Thus $\mathcal Lv=0$. Since $\operatorname{Re}(Z^2)\le-5b_+^2$, the exponential decay as $s\downarrow0$ dominates every power of $s^{-1}$, so extension by zero at $s=0$ is smooth. Its transverse slice norms are bounded for fixed $b_+$, so a sufficiently small positive multiple satisfies the hypotheses and has a strictly positive left-hand side in \eqref{eq:slab}.
\smallbreak

\section{Weighted iterative propagation of vorticity}\label{sec:propagation}
Take $(s_*,x_*)$ and $S$ from Lemma~\ref{lem:stop} and $I$ from Lemma~\ref{lem:epoch}. For a time interval $J$, write $-J=\{-t:t\in J\}$. With $e_1=(1,0,0)$ fix the target ball and observation interval
\begin{equation}\label{eq:target-ball}
 y_*=x_*+de_1,\qquad \mathcal D=B(y_*,d/2),\qquad
 I^+=[\sup I-|I|/2,\sup I].
\end{equation}
Taking the curl eliminates the pressure. Using $(u\cdot\nabla)u=\nabla(|u|^2/2)-u\times\omega$ and $\operatorname{div}u=\operatorname{div}\omega=0$, we obtain $(\partial_t-\Delta)\omega=(\omega\cdot\nabla)u-(u\cdot\nabla)\omega$. For a top time $\bar t$ put $w^{[\bar t]}(s,x)=\omega(\bar t-s,x)$. Since $\partial_s=-\partial_t$,
\begin{equation}\label{eq:reverse-vorticity}
 \mathcal Lw^{[\bar t]}=(u(\bar t-s)\cdot\nabla)w^{[\bar t]}-(w^{[\bar t]}\cdot\nabla)u(\bar t-s).
\end{equation}
Two choices of the top time lead to estimates on the same region. For $\bar t\in I^+$, we combine whole-space regularity with Lemma~\ref{lem:back} to obtain a lower bound on the enstrophy in $\mathcal D$. For $\bar t=0$, regularity on the selected slab gives an upper bound on the same space-time integral if the terminal trace is small.

\subsection{Spatial propagation on the short time interval}
\begin{lemma}[Lower bound in the target ball]\label{lem:target}
Let $(s_*,x_*)$ be any exceptional point and $I$ any interval satisfying the conclusions of Lemma~\ref{lem:epoch} for $s_*$ with the constants fixed there. For every $d\ge A^{140}$, define $\mathcal D$ and $I^+$ by \eqref{eq:target-ball}. There is an absolute constant $C_1$, independent of $d$, the point and the interval, such that
\begin{equation}\label{eq:target-lower}
 \int_{I^+}\!\int_{\mathcal D}|\omega(t,x)|^2\,\mathrm{d}x\,\mathrm{d}t
 \ge \exp(-C_1 A^{17}d^2).
\end{equation}
\end{lemma}

\begin{proof}
\textbf{Scales and coefficients.}
Fix $\bar t\in I^+$ and set
\[
 \tau=A^{-17},\qquad q=d^2/\tau,\qquad K=2^9,\qquad
 r=K\sqrt q,\qquad \sigma=2^{-32}.
\]
Since $|I|\asymp A^{-15}$, for large $A$ we have $100\tau\le |I|/2$ and hence $[\bar t-100\tau,\bar t]\subset I$. For $0\le s\le100$ write
\[
 \widetilde w(s,X)=\omega(\bar t-\tau s,y_*+\sqrt\tau X).
\]
Evaluating $u,\nabla u$ at the indicated physical point, we obtain from \eqref{eq:epoch} and \eqref{eq:reverse-vorticity} that
\[
\begin{aligned}
 |(\partial_s+\Delta_X)\widetilde w|
 &\le \sqrt\tau |u||\nabla_X\widetilde w|
        +\tau|\nabla u||\widetilde w|
 \lesssim A^{-1}|\nabla_X\widetilde w|+A^{-2}|\widetilde w|,\\
 |\widetilde w|+|\nabla_X\widetilde w|
 &\lesssim A^{15}+\sqrt\tau A^{45/2}\lesssim A^{15}.
\end{aligned}
\]
Increasing the absolute threshold for $A$ makes both coefficients in the first bound at most $10^{-3}$. Thus Lemma~\ref{lem:gauss} applies with $m=3$ and $M_{\perp}=CA^{15}$. The physical ball of radius $r\sqrt\tau=Kd$ may extend beyond the regular slab since \eqref{eq:epoch} holds throughout space.
\smallbreak

\textbf{Lower bound to be propagated.}
In this application of \eqref{eq:gauss}, $s$ is the dimensionless Gaussian time. Keep $s$ fixed in the spatial substitution $x=y_*+\sqrt\tau X$, so $\mathrm{d}x=\tau^{3/2}\mathrm{d}X$, and multiply \eqref{eq:gauss} by $\tau^{3/2}$. For $1\le s\le2$, the time $\bar t-\tau s$ belongs to $I$. Hence $h=-s_*-\bar t+\tau s\in[h_0/4,h_0/2]$ and Lemma~\ref{lem:back} applies. Since $A^{140}\sqrt h\le A^{140}\le d$ and $|y_*-x_*|=d$,
\[
 B(x_*,A^{140}\sqrt h)\subset B(y_*,2d)\subset B(y_*,Kd/2).
\]
On the first ball, $|x-y_*|^2/(4\tau s)\le q$. Dropping the nonnegative gradient term and using \eqref{eq:back}, we bound the transformed left-hand side below by
\[
 \int_1^2 e^{-q}A^{-120}h^{-1/2}\,\mathrm{d}s\ge A^{-120}e^{-q}.
\]
\smallbreak

\textbf{Separating the tail from the target ball.}
Put $\lambda=K^2\log(e/\sigma)$. The first term on the transformed right-hand side is at most $CA^{30}\tau^{3/2}e^{-K^2 q/800}$. In the second term, $|x-y_*|^2/(4\sigma\tau)\ge q/(16\sigma)$ for $x\notin\mathcal D$. By \eqref{eq:epoch} the contribution from outside the target ball, including the amplification factor, is bounded by
\[
 CA^{30}(Kd)^3\exp\!\left(\left(\lambda-\frac{1}{16\sigma}\right)q\right).
\]
Divide both errors by $A^{-120}e^{-q}$. Since $K^2/800=327.68$, $\lambda=2^{18}(1+32\log2)<2^{23}$ and $(16\sigma)^{-1}=2^{28}>\lambda+10$, their sum after division is bounded by $CA^{150}(1+d)^3e^{-9q}$. For $d\ge A^{140}$, we have $q=A^{17}d^2\ge A^{297}$ and $A^{150}(1+d)^3\le8q^{150/17+3/2}\le 8q^{11}$. Thus the error tends to zero uniformly in $d$. For all sufficiently large $A$, the remaining term inside the ball therefore satisfies
\[
 \tfrac12 A^{-120}e^{-q}\le
 Ce^{\lambda q}\int_{\mathcal D}|\omega(\bar t,x)|^2\,\mathrm{d}x.
\]
We have thus obtained the following pointwise-in-time bound on the entire observation interval
\begin{equation}\label{eq:target-slice}
 \int_{\mathcal D}|\omega(\bar t,x)|^2\,\mathrm{d}x
 \ge cA^{-120}e^{-(1+\lambda)A^{17}d^2},\qquad \bar t\in I^+.
\end{equation}
Integrating \eqref{eq:target-slice} in $\bar t$ introduces the factor $|I^+|\gtrsim A^{-15}$. The resulting prefactor is bounded below by $cA^{-135}$. Since $135\log A+|\log c|=o(A^{17}d^2)$, enlarging the absolute constant $C_1$ gives \eqref{eq:target-lower}.
\end{proof}

\subsection{Weighted iteration backwards from the terminal time}

Introduce translated coordinates on the selected slab and denote by $w$ the field $w^{[0]}$ in these coordinates. More precisely, set
\begin{equation}\label{eq:slab-coordinates}
 x=x_*+(4+z,\xi),\quad w(s,z,\xi)=\omega(-s,x),\quad
 \mu(\xi)=e^{-\sqrt{1+|\xi|^2}},\quad \xi\in\mathbb R^2.
\end{equation}
By \eqref{eq:regular} and \eqref{eq:reverse-vorticity}, for $0\le s\le S$ and $0<z<L$ we have
\begin{equation}\label{eq:slab-bounds}
 |w|+|\nabla w|\le1,\qquad |\mathcal Lw|\le |w|+|\nabla w|.
\end{equation}
Translation by the transverse coordinates of $x_*$ preserves the integral of $\mu$. In polar coordinates, with $q=\sqrt{1+r^2}$,
\[
 \int_{\mathbb R^2}\mu(\xi)\,\mathrm{d}\xi
 =2\pi\int_0^\infty r e^{-\sqrt{1+r^2}}\,\mathrm{d}r
 =2\pi\int_1^\infty q e^{-q}\,\mathrm{d}q=4\pi/e.
\]
Integrals with only longitudinal limits displayed extend over the entire transverse plane.

\begin{lemma}[Weighted terminal enstrophy]\label{lem:terminal}
In the coordinates above we have
\begin{equation}\label{eq:terminal}
 \int_{10<z<L/2} e^{Lz/(2S)}\mu(\xi)|w(0,z,\xi)|^2\,\mathrm{d}z\,\mathrm{d}\xi>1.
\end{equation}
\end{lemma}

\begin{proof}
Suppose that \eqref{eq:terminal} fails. Take $\delta=2^{-40}$ and $\eta=2^{-32}$ from Proposition~\ref{prop:slab}. Starting from $s_0=0$, we choose successive reverse times $s_j<S$ and define
\begin{align}
 \rho_j^2&=S-s_j,\qquad
 \ell_j=10\cdot 2^{6j},\qquad U_j=L\,2^{-1-39j},\label{eq:iter-scales}\\
 \mathcal Y_j&=\int_{\ell_j<z<U_j}e^{U_j z/\rho_j^2}
       \mu(\xi)|w(s_j,z,\xi)|^2\,\mathrm{d}z\,\mathrm{d}\xi.\label{eq:iter-data}
\end{align}
The negation of \eqref{eq:terminal} is exactly $\mathcal Y_0\le1$, since $\rho_0^2=S$, $\ell_0=10$ and $U_0=L/2$. We propagate $\mathcal Y_j\le1$ until $s_j\ge s_*+h_0/2$. This reaches the whole comparison interval. Indeed, the trace in \eqref{eq:terminal} is taken at $s=0$, the lower bound in \eqref{eq:target-lower} concerns $-I^+$ in reverse time, and \eqref{eq:stop} gives $S-(s_*+h_0/2)\ge h_0/2$.
\smallbreak

\textbf{Step 1. Spatial margins for the iteration.}
Fix the maximum number of steps in advance by setting
\begin{equation}\label{eq:iter-count}
 J_{\max}=6\cdot 2^{43}\lceil\log_2 A\rceil,\qquad
 \log_2 A=(\log A)/(\log 2).
\end{equation}
For $A\ge2$ we have $\lceil\log_2 A\rceil\le 2\log_2 A$. Thus for $j\le J_{\max}$,
\[
 \ell_j\le A^{4+72\cdot2^{43}},\qquad
 U_j\ge L A^{-(1+468\cdot2^{43})}.
\]
Both $4+72\cdot2^{43}$ and $1+468\cdot2^{43}$ are less than $D_0=2^{52}$. By \eqref{eq:powers} and \eqref{eq:geom},
\begin{equation}\label{eq:space-budget}
 \ell_j\le A^{D_0},\qquad U_j\ge L A^{-D_0}=A^{25}d .
\end{equation}
These bounds are independent of the times yet to be chosen. The entire iteration will therefore fit in the slab already fixed in Section~\ref{sec:stop}.
The factor $2^{43}$ in \eqref{eq:iter-count} is the reciprocal of the minimum fraction of remaining time gained at each step. Since $j=O(\log A)$, the spatial losses $2^{6j}$ and $2^{39j}$ are bounded by fixed powers of $A$.
\smallbreak

\textbf{Step 2. Rescaling and the transverse weight.}
Suppose $j<J_{\max}$, $s_j<s_*+h_0/2$ and $\mathcal Y_j\le1$. Write $\rho=\rho_j$, so $h_0/2\le\rho^2\le1$. Set
\[
\begin{gathered}
 a=2\ell_j/\rho,\qquad b_+=U_j/(2\rho),\qquad b_-=\eta b_+,\\
 w_j(\theta,X,\Xi)=w(s_j+\rho^2\theta,\rho X,\rho\Xi),\qquad
 m_\rho(\Xi)=\mu(\rho\Xi)^{1/2},\qquad v=\rho^{3/2}m_\rho w_j .
\end{gathered}
\]
Here $a\ge10$, and by \eqref{eq:space-budget} we have $b_-/a=\eta U_j/(4\ell_j)\ge\eta A^{175}/4\ge100$ for all sufficiently large $A$. The interval $0\le\theta\le1$ corresponds to $[s_j,S]$, and $a/2<X<2b_+$ to $\ell_j<z<U_j$. In the next estimates all derivatives act in the new variables. By \eqref{eq:slab-bounds},
\[
 |(\partial_\theta+\Delta)w_j|\le\rho^2|w_j|+\rho|\nabla w_j|,
 \qquad |w_j|+|\nabla w_j|\le1.
\]
Write $H_\rho=(1+\rho^2|\Xi|^2)^{1/2}$. Direct differentiation gives $|\nabla H_\rho|\le\rho$ and $0\le\Delta H_\rho=2\rho^2/H_\rho-\rho^4|\Xi|^2/H_\rho^3\le2\rho^2$. Since $m_\rho=e^{-H_\rho/2}$,
\[
 |\nabla m_\rho|\le \rho m_\rho/2,\qquad
 |\Delta m_\rho|\le m_\rho\bigl(\tfrac14|\nabla H_\rho|^2+\tfrac12|\Delta H_\rho|\bigr)
 \le 2\rho^2 m_\rho .
\]
It follows that $\rho^{3/2}m_\rho|\nabla w_j|\le|\nabla v|+\rho|v|/2$. With $\mathcal L_j=\partial_\theta+\Delta_{X,\Xi}$, the product rule reads
\[
 \mathcal L_jv=\rho^{3/2}
 \big(m_\rho\mathcal L_jw_j+
       2\nabla_\Xi m_\rho\cdot\nabla_\Xi w_j+(\Delta_\Xi m_\rho)w_j\big).
\]
The drift term and the cross term involving $\nabla_\Xi m_\rho$ each contribute at most $\rho^{5/2}m_\rho|\nabla w_j|$. The zeroth-order terms contribute at most $3\rho^2|v|$. The gradient comparison now gives
\begin{equation}
\begin{aligned}
 |\mathcal L_jv|
 &\le 3\rho^2|v|+2\rho\,\rho^{3/2} m_\rho|\nabla w_j|
 \le 4\rho^2 |v|+2\rho|\nabla v|,\\
 |v|+|\nabla v|&\le 4\rho^{3/2} m_\rho.
\end{aligned}
\label{eq:drift}
\end{equation}
For fixed $\theta,X$, use \eqref{eq:drift} and $\mathrm{d}\Xi=\rho^{-2}\mathrm{d}\xi$ to obtain
\[
 \int_{\mathbb R^2} W[v]\,\mathrm{d}\Xi
 \le16\rho^3\int_{\mathbb R^2}\mu(\rho\Xi)\,\mathrm{d}\Xi
 \le16\rho\int_{\mathbb R^2}e^{-|\xi|}\,\mathrm{d}\xi
 =32\pi\rho<128 .
\]
On the initial slice, $\mathrm{d}X\,\mathrm{d}\Xi=\rho^{-3}\mathrm{d}z\,\mathrm{d}\xi$. This factor cancels the $\rho^3$ in $|v|^2$, and $b_+X=U_jz/(2\rho^2)$. Since $z>0$,
\[
 \int_{a/2<X<2b_+} e^{b_+X}|v(0,X,\Xi)|^2\,\mathrm{d}X\,\mathrm{d}\Xi
 =\int_{\ell_j<z<U_j} e^{U_j z/(2\rho^2)}\mu(\xi)|w(s_j,z,\xi)|^2\,\mathrm{d}z\,\mathrm{d}\xi
 \le \mathcal Y_j\le1 .
\]
The time substitution contributes $\mathrm{d}\theta=\rho^{-2}\mathrm{d}s$. The space-time Jacobian is therefore $\rho^{-5}$. In the coordinates of Proposition~\ref{prop:slab} we have
\[
\begin{aligned}
 32a<X<b_-/2&\ \Longleftrightarrow\ 64\ell_j<z<\eta U_j/4,\\
 b_-X/16&=\eta U_j z/(32\rho^2),\qquad ab_-=\eta\ell_jU_j/\rho^2,\\
 |v|^2\,\mathrm{d}X\,\mathrm{d}\Xi\,\mathrm{d}\theta
 &=\rho^{-2}\mu(\xi)|w|^2\,\mathrm{d}z\,\mathrm{d}\xi\,\mathrm{d}s .
\end{aligned}
\]
Since $\rho\le1$, \eqref{eq:drift} implies the differential inequality required there. Dropping the gradient term on the left of \eqref{eq:slab} and multiplying by $\rho^2$ gives
\begin{equation}\label{eq:iter-output}
\begin{aligned}
 &\int_{s_j}^{s_j+\delta\rho_j^2/4}
 \int_{64\ell_j<z<\eta U_j/4}
 e^{\eta U_j z/(32\rho_j^2)}\mu(\xi)|w(s,z,\xi)|^2\,\mathrm{d}z\,\mathrm{d}\xi\,\mathrm{d}s\\
 &\hspace{25mm}\le C\rho_j^2 \exp(-\eta\ell_j U_j/\rho_j^2).
\end{aligned}
\end{equation}

\textbf{Step 3. Selecting time slices and covering the interval.}
Let $Z_j(s)$ denote the spatial integral in \eqref{eq:iter-output}. Choose
\[
 s_j+\delta\rho_j^2/8\le s_{j+1}\le s_j+\delta\rho_j^2/4
\]
so that $Z_j(s_{j+1})$ does not exceed its average over this half-interval. The recursions in \eqref{eq:iter-scales} give $\ell_{j+1}=64\ell_j$ and $U_{j+1}=\eta U_j/128$. Comparing the remaining times and the exponential slopes yields
\begin{equation}\label{eq:iter-comparison}
\begin{gathered}
 (1-\delta/4)\rho_j^2\le\rho_{j+1}^2\le(1-\delta/8)\rho_j^2,\\
 \frac{U_{j+1}/\rho_{j+1}^2}{\eta U_j/(32\rho_j^2)}
 =\frac{\rho_j^2}{4\rho_{j+1}^2}\le\frac{1}{4(1-\delta/4)}<1 .
\end{gathered}
\end{equation}
The two spatial intervals have the same left endpoint $64\ell_j$, and $U_{j+1}=\eta U_j/128<\eta U_j/4$. Since $z>0$, \eqref{eq:iter-comparison} bounds the new weight by the output weight. Restriction to the new interval followed by averaging over a time interval of length $\delta\rho_j^2/8$ gives
\[
 \mathcal Y_{j+1}\le Z_j(s_{j+1})
 \le\frac{8}{\delta\rho_j^2}
 \int_{s_j+\delta\rho_j^2/8}^{s_j+\delta\rho_j^2/4} Z_j(s)\,\mathrm{d}s
 \le\frac{8C}{\delta}e^{-\eta\ell_jU_j/\rho_j^2}\le1.
\]
The last bound holds uniformly in $j$ because $\ell_j\ge10$, $U_j\ge A^{25}d$ and $\rho_j^2\le1$. Hence the same bound $\mathcal Y_j\le1$ is recovered at each step, with no accumulation of constants.
Let $J$ be the first index for which $s_J\ge s_*+h_0/2$. If the iteration runs for $J_{\max}$ steps, then $\rho_0^2=S\le1$, $\delta/8=2^{-43}$ and \eqref{eq:iter-comparison} yield
\[
\begin{aligned}
 \rho_{J_{\max}}^2
 &\le (1-2^{-43})^{J_{\max}}S
 \le \exp(-6\lceil\log_2 A\rceil)\\
 &\le A^{-6}\le h_0/2\le S-(s_*+h_0/2).
\end{aligned}
\]
Thus $J$ exists and $J\le J_{\max}$. The second half of each time window serves to choose $s_{j+1}$, while \eqref{eq:iter-output} controls the entire interval $[s_j,s_{j+1}]$. These intervals cover $[0,s_*+h_0/2]$ without gaps.
\smallbreak

\textbf{Step 4. Comparison on the fixed target ball.}
For $x\in\mathcal D$ we have $d/2-4<z<3d/2-4$ and $|\xi|\le d/2$. By \eqref{eq:space-budget}, for $0\le j<J$ and sufficiently large $A$,
\[
 64\ell_j\le64A^{D_0}<d/3<z<2d<\eta A^{25}d/4\le\eta U_j/4 .
\]
The projection of $\mathcal D$ onto the $z$-axis lies in every output interval. The transverse cross section is unrestricted. On $\mathcal D$ we have $\sqrt{1+|\xi|^2}\le d$, whence
\[
 e^{\eta U_j z/(32\rho_j^2)}\mu(\xi)
 \ge \exp\!\left(\eta A^{25}d^2/96-d\right).
\]
\smallbreak

Restrict \eqref{eq:iter-output} to $[s_j,s_{j+1}]\times\mathcal D$. In summing the steps we may use $\rho_{j+1}^2\le(1-\delta/8)\rho_j^2$ directly to get
\[
 \sum_{j=0}^{J-1}\rho_j^2 e^{-\eta\ell_jU_j/\rho_j^2}
 \le \sum_{j=0}^\infty S(1-\delta/8)^j=8S/\delta\le8/\delta .
\]
The geometric sum is independent of $J_{\max}$. We conclude that
\begin{equation}\label{eq:target-upper}
 \int_0^{s_*+h_0/2}\!\int_{\mathcal D}|\omega(-s,x)|^2\,\mathrm{d}x\,\mathrm{d}s
 \le C_\delta\exp\!\left(-\eta A^{25}d^2/96+d\right).
\end{equation}
We can now compare the two estimates on the same set. By \eqref{eq:target-lower}, the change of variables $s=-t$ and the inclusion $-I^+\subset[0,s_*+h_0/2]$,
\[
 \begin{aligned}
 e^{-C_1 A^{17}d^2}
 &\le \int_{I^+}\!\int_{\mathcal D}|\omega(t,x)|^2\,\mathrm{d}x\,\mathrm{d}t
 =\int_{-I^+}\!\int_{\mathcal D}|\omega(-s,x)|^2\,\mathrm{d}x\,\mathrm{d}s\\
 &\le\int_0^{s_*+h_0/2}\!\int_{\mathcal D}|\omega(-s,x)|^2\,\mathrm{d}x\,\mathrm{d}s .
 \end{aligned}
\]
Combining this with \eqref{eq:target-upper}, taking logarithms and dividing by $A^{17}d^2$ would give
\[
 \frac{\eta}{96}A^8\le C_1+\frac{1}{A^{17}d}
       +\frac{\log C_\delta}{A^{17}d^2}.
\]
The left side tends to infinity with $A$ and the right side stays bounded. The contradiction proves \eqref{eq:terminal}.
\end{proof}

\subsection{Conditions for iterating a slab estimate}\label{sec:account}
We now give sufficient conditions for fixing the width before the search. Use normalized coordinates $(\sigma,X,\Xi)$ with $\Xi\in\mathbb R^2$. Suppose a one-step estimate on $a/2<X<2b$ with initial trace $\int_{a/2<X<2b} e^{bX}|v(0)|^2\,\mathrm{d}X\,\mathrm{d}\Xi\le1$ gives
\begin{equation}\label{eq:template}
 \int_0^\theta\int_{c_1a<X<c_2b} e^{\lambda bX} W[v]\,
 \mathrm{d}X\,\mathrm{d}\Xi\,\mathrm{d}\sigma \le C e^{-c_3ab}.
\end{equation}
Here $0<\theta<1$, $c_1\ge1$, $0<c_2\le2$ and $\lambda,c_3,C>0$ are fixed independently of $A$ and the step index. We apply \eqref{eq:template} only when $c_1a<c_2b$ and all remaining hypotheses of the linear estimate hold. Fix $\nu\in(0,1)$, independent of $A$ and $j$, such that
\[
 \nu\le\tfrac12\min\{c_2,\lambda(1-\theta)\}.
\]
Take $a=2\ell_j/\rho_j$ and $b=U_j/(2\rho_j)$. Require $2c_1\ell_j<\nu U_j$ at each step. As in \eqref{eq:iter-output}, the output interval in $z$ is $(2c_1\ell_j,c_2 U_j/2)$ and the exponential slope is $\lambda U_j/(2\rho_j^2)$. Choose $s_{j+1}$ in the second half of the output window by averaging and set
\[
 \ell_{j+1}=2c_1\ell_j,\qquad U_{j+1}=\nu U_j .
\]
The new interval lies inside the output interval. The time choice gives $(1-\theta)\rho_j^2\le\rho_{j+1}^2\le(1-\theta/2)\rho_j^2$, so
\[
 \frac{U_{j+1}/\rho_{j+1}^2}{\lambda U_j/(2\rho_j^2)}
 =\frac{2\nu}{\lambda}\frac{\rho_j^2}{\rho_{j+1}^2}
 \le\frac{2\nu}{\lambda(1-\theta)}\le1.
\]
Consequently $\mathcal Y_{j+1}\le(2C/\theta)\exp(-c_3\ell_jU_j/\rho_j^2)$. The induction closes if this bound is at most one uniformly in $j$. If the output were unweighted, so that $\lambda=0$, this comparison could not give a positive $\nu$.
\smallbreak

Let $a_\theta=-\log(1-\theta/2)$. Since $S/h_0\le N$, the number of steps needed to reach $s_*+h_0/2$ is at most
\[
 J_\theta=\left\lceil\frac{\log(2S/h_0)}{a_\theta}\right\rceil
 \le J_{\rm pre}:=\left\lceil\frac{\log(2N)}{a_\theta}\right\rceil .
\]
Indeed, after $J_\theta$ steps the remaining time is at most $h_0/2$. The upper bound $J_{\rm pre}$ is known before choosing the slab. With $B=\max\{2c_1,\nu^{-1}\}$ the loss at either spatial endpoint is at most
\[
 B^{J_{\rm pre}}\le B(2N)^{(\log B)/a_\theta}.
\]
For instance, $U_0/\ell_0>B^{2J_{\mathrm{pre}}}$ ensures that, for $j<J_{\mathrm{pre}}$,
\[
 \frac{U_{j+1}}{\ell_{j+1}}
 =\frac{U_0}{\ell_0}\left(\frac{\nu}{2c_1}\right)^{j+1}
 \ge\frac{U_0}{\ell_0}B^{-2J_{\mathrm{pre}}}>1 .
\]
This gives the required separation $2c_1\ell_j<\nu U_j$. Since $N=O(A^3)$, the required ratio grows at most polynomially in $A$. The trace threshold and the other hypotheses of each linear estimate must still be checked separately.
\smallbreak

For Proposition~\ref{prop:slab}, take $b=b_+$ and
\[
 (\theta,c_1,c_2,\lambda,c_3,\nu)
 =(\delta/4,32,\eta/2,\eta/16,\eta,\eta/128).
\]
Here $\ell_{j+1}=64\ell_j$ and \eqref{eq:space-budget} supplies the required separation. For Lemma~\ref{lem:half}, take $\kappa_0=2^{-20}$ and
\[
 (\theta,c_1,c_2,\lambda,c_3,\nu)
 =(1/2,64,1/2,\kappa_0/32,\kappa_0,\kappa_0/256).
\]
Now $\ell_{j+1}=128\ell_j$. The bounds following \eqref{eq:alternative-width} ensure separation, and $\rho_j\le\sqrt S\lesssim A^{-1}$ gives small coefficients in \eqref{eq:drift} from the first step.

\section{Critical mass concentration and proof of the main theorems}\label{sec:mass}
\subsection{From terminal enstrophy to cubic velocity mass}
\begin{proof}[Proof of Proposition~\ref{prop:mass}]
Since $S\ge h_0$, the weight $e^{Lz/(2S)}$ is at most $e^{L^2/(4h_0)}$ on $10<z<L/2$. Applying this upper bound to the longitudinal weight in Lemma~\ref{lem:terminal} and keeping the transverse factor $\mu$, we deduce from \eqref{eq:terminal} that
\begin{equation}\label{eq:terminal-strip}
 \int_{10<z<L/2}\mu |w(0)|^2\,\mathrm{d}z\,\mathrm{d}\xi>e^{-L^2/(4h_0)} .
\end{equation}
Choose $\psi\in C_c^\infty((0,L))$ with $0\le\psi\le1$, $\psi=1$ on $[10,L/2]$ and $|\psi'|\le C$. In this calculation $u,\omega$ are evaluated at time zero. Write $\Omega=\{x:0<z<L\}$ in the coordinates of \eqref{eq:slab-coordinates} and set $F=\psi\mu\omega$, extended by zero outside $\Omega$. Then
\[
 \curl F=\psi\mu\curl\omega+\mu\psi'e_1\times\omega
                +\psi\nabla\mu\times\omega .
\]
The bound on $|\nabla\omega|$ in \eqref{eq:regular} controls the first term. Since $|\omega|\le1$ and $|\nabla\mu|\le\mu$, it follows that $|F|+|\curl F|\le C\mu$ on $\Omega$. Using $\int_\Omega\mu^{3/2}\,\mathrm{d}x=L\int_{\mathbb R^2}\mu^{3/2}\,\mathrm{d}\xi$ gives
\[
 \|F\|_{3/2}+\|\operatorname{curl}F\|_{3/2}\le C L^{2/3}.
\]
Integrating by parts in the curl and applying H\"older's inequality, we obtain
\[
 e^{-L^2/(4h_0)}<
 \int_{\mathbb R^3}\psi\mu|\omega|^2\,\mathrm{d}x
 =\int_{\mathbb R^3}u\cdot\operatorname{curl}F\,\mathrm{d}x
 \le CL^{2/3}\|u\|_{L^3(\Omega)} .
\]
For the integration by parts take $F_n=\chi(\xi/n)F$, where $\chi\in C_c^\infty(\mathbb R^2)$ equals one on the unit disk. Writing $\chi_n=\chi(\xi/n)$, we have $\curl F_n=\chi_n\curl F+\nabla\chi_n\times F$ and
\[
 \left|\int u\cdot(\nabla\chi_n\times F)\,\mathrm{d}x\right|
 \le Cn^{-1}\|u\|_{L^3(\Omega)}\|F\|_{3/2}
 \le Cn^{-1}L^{2/3}\|u\|_{L^3(\Omega)}\longrightarrow0 .
\]
Dominated convergence applies to the two remaining integrals because $\psi\mu|\omega|^2$ and $|u|\,|\curl F|$ are integrable. Cubing the resulting estimate gives
\begin{equation}\label{eq:cubic-slab}
 \int_{\Omega}|u(0,x)|^3\,\mathrm{d}x
 \ge cL^{-2}\exp\!\left(-3L^2/(4h_0)\right)
 \ge \exp(-A^{Q_0}).
\end{equation}
The last inequality follows from $L^2/h_0=A^{2F_0+5}$ and $Q_0=2F_0+7$, which give $3L^2/(4h_0)+2\log L-\log c\le A^{Q_0}$ for large $A$. Finally, by \eqref{eq:stop}, on $\Omega$ we have
\[
 1<x_1=x_{*,1}+4+z<N(4+L)\le A^{P_0},
\]
using $N=\lceil C_0A^3\rceil$ and $P_0=F_0+5$. Thus \eqref{eq:cubic-slab} implies \eqref{eq:mass}. All lower thresholds on $A$ depend only on absolute constants, so their maximum fixes $A_0$.
\end{proof}

\begin{remark}[Dependence on the width]
The first bound in \eqref{eq:cubic-slab} uses only \eqref{eq:slab-bounds}, \eqref{eq:terminal}, $S\ge h_0$ and sufficiently large $L$. With $L=A^{F_0}$ it gives a mass of at least $e^{-A^{Q_\sharp}}$ for $Q_\sharp=2F_0+5$, since $2F_0\log A-\log c\le A^{Q_\sharp}/4$ for large $A$. Applying the next two arguments with $Q_\sharp$ gives a limsup of at least $1$ at $1/Q_\sharp$ and hence an infinite limsup at $1/Q_0<1/Q_\sharp$. This last comparison uses the two extra powers in \eqref{eq:powers}. 
\end{remark}

\subsection{Counting scales at a common physical time}
\begin{proof}[Proof of Theorem \ref{thm:regularity}]
First suppose $A\ge A_0$, with $A_0$ from Proposition \ref{prop:mass}. Fix $x_0\in\mathbb R^3$ and put $M_{\mathrm{obs}}=|u(T,x_0)|$. The desired bound is immediate if $M_{\mathrm{obs}}\sqrt T\le 2\sqrt2$. Otherwise $[2/M_{\mathrm{obs}},\sqrt{T/2}]$ is nonempty. For each $r$ in this interval set
\begin{equation}\label{eq:scaling}
 u^{[r]}(s,y)=r u(T+r^2s,x_0+ry),\qquad
 p^{[r]}(s,y)=r^2 p(T+r^2s,x_0+ry).
\end{equation}
Since $T-2r^2\ge0$, this solution is defined on $[-2,0]$. Every term of the momentum equation acquires the factor $r^3$, while the divergence acquires $r^2$. Also $\|u^{[r]}(s)\|_3=\|u(T+r^2s)\|_3\le A$ and $|u^{[r]}(0,0)|=rM_{\mathrm{obs}}\ge2$. Returning to $x=x_0+ry$ in \eqref{eq:mass} cancels the Jacobian against the cubic power of the velocity and gives
\[
 \int_{r<x_1-x_{0,1}<A^{P_0}r}|u(T,x)|^3\,\mathrm{d}x\ge e^{-A^{Q_0}}.
\]
Set $\lambda_j=(2/M_{\mathrm{obs}})A^{jP_0}$. The nonnegative integers with $\lambda_j\le\sqrt{T/2}$ are precisely $0\le j\le\lfloor X\rfloor$, where
\[
 X=\frac{\log\!\big(M_{\mathrm{obs}}\sqrt T/(2\sqrt2)\big)}{P_0\log A}.
\]
Only the left endpoint $\lambda_j$ of $(\lambda_j,\lambda_{j+1})$ is used as the scale in \eqref{eq:scaling}. The last slab is therefore admissible even if $\lambda_{\lfloor X\rfloor+1}>\sqrt{T/2}$. The longitudinal projections are disjoint regardless of the stopping times and transverse positions. Since all lower bounds hold at time $T$ and use the same reference plane $x_1=x_{0,1}$, summing gives
\begin{equation}\label{eq:count}
 A^3\ge\|u(T)\|_3^3
 \ge(1+\lfloor X\rfloor)e^{-A^{Q_0}}
 \ge\frac{\log\!\big(M_{\mathrm{obs}}\sqrt T/(2\sqrt2)\big)}{P_0\log A}\,e^{-A^{Q_0}} .
\end{equation}
Since $1+\lfloor X\rfloor\ge X$, \eqref{eq:count} gives
\[
 \log\!\frac{M_{\mathrm{obs}}\sqrt T}{2\sqrt2}
 \le P_0 A^3\log A\,e^{A^{Q_0}}.
\]
Exponentiating and taking the supremum over $x_0$ proves \eqref{eq:precise}. Since $\log(P_0 A^3\log A)=o(A^{Q_0})$, the right side of \eqref{eq:precise} is bounded by $\Ex_2(CA^{Q_0})$. For $2\le A<A_0$, apply \eqref{eq:precise} with $A_0$ in place of $A$ and increase $C$ to absorb this fixed bound.
\end{proof}

\needspace{9\baselineskip}
\subsection{A necessary condition for finite-time blow-up}
\begin{proof}[Proof of Theorem \ref{thm:blowup}]
Suppose that the limsup in \eqref{eq:limsup} is less than $1$. Choose $c_*\in(0,1)$ strictly larger than this limsup. There is $t_1<T_*$ such that $\|u(s)\|_3\le c_*\Lambda(s)^{1/Q_0}$ for $t_1\le s<T_*$. To control the earlier part of the time interval, set
\[
  B=\max\{A_0,\sup_{0\le s\le t_1}\|u(s)\|_3\}<\infty .
\]
Finiteness follows from continuity into $H^1$ and interpolation. For $t\ge\max\{t_1,T_*/2\}$ sufficiently close to $T_*$ we have $c_*\Lambda(t)^{1/Q_0}\ge B$. By monotonicity of $\Lambda$ and the late-time bound,
\[
  \sup_{0\le s\le t}\|u(s)\|_3\le\mathcal A(t):=c_*\Lambda(t)^{1/Q_0}.
\]
Apply Theorem~\ref{thm:regularity} in the precise form \eqref{eq:precise} on $[0,t]$ with $A=\mathcal A(t)$. Since $t\ge T_*/2$, there is a constant $K_{T_*}$ depending only on $T_*$ such that
\[
 \log(1+\|u(t)\|_\infty)
 \le K_{T_*}+P_0 \mathcal A(t)^3\log \mathcal A(t)\,\exp(\mathcal A(t)^{Q_0}).
\]
Put $\ell=\Lambda(t)$. Since $\mathcal H(t)=e^\ell$, $\mathcal A(t)^{Q_0}=c_*^{Q_0}\ell$ and $\mathcal A(t)^3\log \mathcal A(t)\le \mathcal A(t)^{Q_0}\le\ell$, we have
\[
 0\le\frac{\log(1+\|u(t)\|_\infty)}{\mathcal H(t)}
 \le K_{T_*} e^{-\ell}+P_0\ell e^{-(1-c_*^{Q_0})\ell}\longrightarrow0 .
\]
The decay follows from $1-c_*^{Q_0}>0$. On a final time interval the ratio is therefore at most $1/4$, and hence
\[
 \|u(t)\|_\infty^2\le e^{\mathcal H(t)/2}
 \le e^{e/2}+\sqrt{T_*}\,(T_*-t)^{-1/2}.
\]
The right side is integrable, and classical regularity gives boundedness on the remaining compact interval. Thus $\int_0^{T_*}\|u(t)\|_\infty^2\,\mathrm{d}t<\infty$. Proposition~\ref{prop:extension} gives a classical extension beyond $T_*$, contradicting maximality. This proves \eqref{eq:limsup}. Finally, choose $t_n\uparrow T_*$ along which the ratio in \eqref{eq:limsup} is at least $1/2$. Multiplication by $\Lambda(t_n)^{1/Q_0-\gamma}\to\infty$ proves \eqref{eq:subcritical}.
\end{proof}
\smallbreak

Proposition~\ref{prop:extension} is used only in the last step. More generally, with $\exp(\beta_0 A^{Q_0})$ in place of $\exp(A^{Q_0})$ in \eqref{eq:precise}, where $\beta_0>0$ is fixed, the same proof works for every $0<c_*<\beta_0^{-1/Q_0}$. Indeed, the polynomial factor is $O(\ell)$ and the decay factor is $e^{-(1-\beta_0 c_*^{Q_0})\ell}$. This gives the lower bound $\beta_0^{-1/Q_0}$ in \eqref{eq:limsup}.

\needspace{7\baselineskip}
\subsection{How the mass lower bound determines the number of exponentials}\label{sec:height}
Let $M=|u(T,x_0)|>0$ and let $M_0>0$ be the normalized speed threshold. Suppose each $r\in[M_0/M,\sqrt{T/2}]$ gives a terminal mass of at least $m(A)>0$, with disjoint regions for scales in geometric progression of ratio $R(A)>1$. If $M\sqrt T>\sqrt2 M_0$, the count in \eqref{eq:count} gives
\begin{equation}\label{eq:height}
 \log\frac{M\sqrt T}{\sqrt2 M_0}
 \le \frac{A^3\log R(A)}{m(A)} .
\end{equation}


\step{Counting annuli in Tao's frequency estimate.}
Under the hypotheses of \cite[Theorem~5.1]{T}, translate $(t_0,x_0)$ to $(0,0)$. Tao's $A_j$ are fixed powers of $A$ and the threshold is $|P_{N_0}u(0,0)|\ge A_1^{-1}N_0$. In \cite[(5.8)]{T} one has $A_4^2 N_0^{-2}\le T_2\le T/A_4$. The regular annulus in \cite[(5.9)--(5.10)]{T} yields a vorticity lower bound in \cite[(5.17)]{T}. The conversion on pp.~40--41 of \cite{T} gives the unnumbered cubic velocity estimate on p.~41. With $r=\sqrt{T_2}$ and absolute constants absorbed into $C$, this reads
\[
 \int_{r\le |x|\le e^{A_7}r}|u(0,x)|^3\,\mathrm{d}x
 \ge \exp\!\bigl(-\exp(CA^C)\bigr),
 \qquad \frac{A_4}{N_0}\le r\le\sqrt{\frac{T}{A_4}} .
\]
If $TN_0^2<A_4^3$, the desired frequency bound already holds. Otherwise take $r_j=(A_4/N_0)e^{jA_7}$ for $j\ge0$. The time scales $r_j^2$ have ratio $e^{2A_7}$, so we retain every other scale from the progression on p.~41 of \cite{T}. Adjacent annuli meet only on spheres of measure zero. The number $n$ of admissible radii satisfies
\[
 \frac{1}{2A_7}\log\frac{TN_0^2}{A_4^3}
 \le n
 =1+\left\lfloor\frac{1}{2A_7}\log\frac{TN_0^2}{A_4^3}\right\rfloor
 \le A^3\exp\!\bigl(\exp(CA^C)\bigr).
\]
The last inequality follows by summing the mass bounds at time zero. Solving for $TN_0^2$ gives a triple-exponential upper bound. This count concerns the frequency $N_0$. Tao then deduces the velocity estimate in \cite[Section~6]{T}.

\step{Counting parallel slabs.}
Our starting quantity is the speed $M$ itself. By \eqref{eq:mass} and Proposition~\ref{prop:improve} we can use $M_0=2$, $R(A)=A^P$ and $m(A)=\exp(-A^Q)$ in \eqref{eq:height}, with $(P,Q)=(P_0,Q_0)$ or $(405,805)$. Thus, for $M\sqrt T>2\sqrt2$,
\[
 \log\frac{M\sqrt T}{2\sqrt2}
 \le P A^3\log A\,\exp(A^Q).
\]
The scale ratio enters the count only through its logarithm. The decisive term is the reciprocal of the mass lower bound per region. For the annuli above this term is double exponential in a power of $A$. For the slabs, \eqref{eq:stop-summary} and \eqref{eq:cubic-slab} keep it single exponential because $L^2/h_0$ is polynomial in $A$. Exponentiating the last display gives the double-exponential speed bound.

\section{Improved exponents and further consequences}\label{sec:further}
Proposition~\ref{prop:slab} allows lower-order coefficients of size ten. For the rescaled vorticity, \eqref{eq:stop-summary} and \eqref{eq:drift} bound both coefficients by $O(A^{-1})$ uniformly from the first step. This smallness allows a longer time window in the linear estimate and reduces the powers in the terminal mass bound. Section~\ref{sec:account} identifies the parameters that change.

\subsection{Improved exponents on a short time interval}
\begin{proposition}[Improved exponents]\label{prop:improve}
After increasing the absolute threshold $A_0$ and, if necessary, the absolute constant $C$ in the coarse velocity bound, Proposition~\ref{prop:mass} and Theorems~\ref{thm:regularity} and \ref{thm:blowup} hold with $(P_0,Q_0)$ replaced throughout by
\begin{equation}\label{eq:improved}
 P=405,\qquad Q=805.
\end{equation}
In particular, if $T_*<\infty$ then $\limsup_{t\uparrow T_*}\|u(t)\|_3/\Lambda(t)^{1/805}\ge1$.
\end{proposition}

Proposition~\ref{prop:slab} covers a fraction $\delta/4$ of the remaining time. The next lemma covers half of the remaining time. Averaging over the second half of its output interval then selects $s_{j+1}$ with $\rho_j^2/4\le s_{j+1}-s_j\le\rho_j^2/2$.

\begin{lemma}[A slab estimate for small coefficients]\label{lem:half}
Let $a\ge2^{22}$, $b\ge256a$, $\varepsilon_0'=2^{-12}$ and $\kappa_0=2^{-20}$. Suppose $v$ is smooth on $0\le s\le1$, $a/2<x<2b$, $\xi\in\mathbb R^2$, with
\[
 |\eL v|\le\varepsilon_0'(|v|+|\nabla v|),\quad
 \sup_{s,x}\int_{\mathbb R^2}W[v]\,\mathrm{d}\xi\le128,\quad
 \int_{a/2<x<2b}e^{bx}|v(0,y)|^2\,\mathrm{d}y\le1 .
\]
Then for an absolute $C$,
\begin{equation}\label{eq:half}
 \int_0^{1/2}\!\int_{64a<x<b/2}e^{\kappa_0 bx/32}W[v]\,\mathrm{d}y\,\mathrm{d}s
 \le C e^{-\kappa_0 ab}.
\end{equation}
\end{lemma}

\begin{proof} 
We first derive a quadratic weight by averaging Gaussian estimates over their centers. A second weight then gives \eqref{eq:half}. 

\step{Step 1. A fixed time shift in the Gaussian.}
Fix $3a/4<\zeta<5b/4$, write $X=x-\zeta$ and $r=\zeta/4$. If $|X|<r$ then $a/2<3\zeta/4<x<5\zeta/4<2b$. Use the cutoff $V=\psi(X/r)v$ of Section~\ref{sec:weights}. Set
\[
 \begin{gathered}
 z=1+s,\quad Z=2,\quad \alpha=\frac{r^2}{64}=\frac{\zeta^2}{1024},
 \quad \Phi(z)=-\log(z/2)+z/2,\\
 g=-X^2/(4z)-\tfrac12\log z+\alpha\Phi(z),\qquad
 \vartheta=z+z^2/2 .
 \end{gathered}
\]
Apply the integrated form of Lemma~\ref{lem:conj} on $[0,1]$ with $z=1+s$ and $Z=2$. Here $F_g=\alpha/2-\alpha/z$ and $\vartheta F_g=\alpha(z^2/4-1)$. Thus $\vartheta'-\vartheta/z=z/2$ and $\tfrac12(\vartheta F_g)'=\alpha z/4$, which give
\[
 (\vartheta E_g)'\ge\int e^g\left(\frac z2|V_x|^2+
 (1+z)|\nabla_\xi V|^2+\frac{\alpha z}{4}|V|^2
 -\frac{\vartheta}{2}|\eL V|^2\right)\,\mathrm{d}y .
\]
On $|X|<r/2$, $\alpha\ge2$ and $\vartheta\le4$, so the parentheses dominate $(1/2-4(\varepsilon_0')^2)W[v]\ge W[v]/4$. On the cutoff layer $\Phi(z)\le\log2+1/2<6/5$, whereas $X^2/(4z)\ge r^2/32=2\alpha$. Thus $g\le-4\alpha/5$ there. The slice bound and the cutoff derivative bounds give an integrated error of at most $Cr e^{-4\alpha/5}$.
\smallbreak

At the upper endpoint $F_g(1)=0$, so the slice bound and cutoff derivatives give $(\vartheta E_g)(1)\le Cr e^\alpha$. At the lower endpoint $F_g(0)=-\alpha/2$. Discard the gradient term of negative sign and use $x\ge3\zeta/4$ to obtain
\[
 -(\vartheta E_g)(0)
 \le C\alpha e^{6\alpha/5-3b\zeta/4}
       \int_{a/2<x<2b}e^{bx}|v(0)|^2\,\mathrm{d}y
 \le C\alpha e^{6\alpha/5-3b\zeta/4}.
\]
For $0\le s\le3/4$, put $w_0=1-z/2\ge1/8$. Then
\[
 \Phi(z)=1-\log(1-w_0)-w_0
   \ge1+w_0^2/2\ge1+1/128 .
\]
For $|X|<1$ we also have $z^{-1/2}e^{-X^2/(4z)}\ge 2^{-1/2}e^{-1/4}$. Integrating and dividing by $e^{(1+1/128)\alpha}$ yields
\begin{equation}\label{eq:fixed-centre}
 \int_0^{3/4}\!\int_{|x-\zeta|<1} W[v]\,\mathrm{d}y\,\mathrm{d}s
 \le C\left(r e^{-\zeta^2/2^{17}}+\alpha e^{-b\zeta/2}\right).
\end{equation}
The upper endpoint contributes $Cr e^{-\alpha/128}$, with $\alpha/128=\zeta^2/2^{17}$. The layer term is smaller after the same division. For the initial trace,
\[
 (6/5-1-1/128)\alpha-3b\zeta/4
 \le \zeta^2/5120-3b\zeta/4\le-b\zeta/2 ,
\]
since $\zeta<5b/4$. The shift $z=1+s$ keeps the weight regular at zero, so it suffices to average over centers.

\step{Step 2. A uniform quadratic weight.}
Multiply \eqref{eq:fixed-centre} by $e^{4\kappa_0\zeta^2}$ and integrate over the indicated range of centers. Since $4\kappa_0=2^{-18}$ and $4\kappa_0\zeta^2\le b\zeta/4$, the right-hand integral is bounded by
\[
 C\int_0^\infty\left(\zeta e^{-\zeta^2/2^{18}}+\zeta^2e^{-\zeta/4}\right)\,\mathrm{d}\zeta<\infty .
\]
For each $a<x<b$ the full interval $|\zeta-x|<1$ lies in the range of centers and $4\zeta^2\ge2x^2$ there. Integrating over this interval gives a factor of $2$ after applying Tonelli's theorem. Hence
\begin{equation}\label{eq:fixed-X}
 \mathcal I_0:=\int_0^{3/4}\!\int_{a<x<b}e^{2\kappa_0 x^2}W[v]\,\mathrm{d}y\,\mathrm{d}s\le C .
\end{equation}

\step{Step 3. A growing weight for the longer time interval.}
Choose $\sigma_0\in[2/3,3/4]$ at which the spatial integral in \eqref{eq:fixed-X} is at most $12\mathcal I_0$. On $[0,\sigma_0]$ set
\[
 \beta=\kappa_0 b/2,\qquad
 g=\beta(\sigma_0-s)x+\kappa_0x^2,\qquad
 \vartheta=e^{\kappa_0s},\qquad \pi_g=g_x .
\]
Take a new cutoff $V=\psi(x)v$ supported in $(a,b)$ and equal to $v$ on $[2a,b/2]$, with the first two derivatives of $\psi$ bounded uniformly. Set $f=e^{g/2}V$. In the general identity preceding \eqref{eq:grow}, use the present value of $\beta$, together with $\gamma=\kappa=\kappa_0$ and $s_{\mathrm m}=\sigma_0$. We obtain
\[
\begin{aligned}
 (\vartheta E_g)'\ge\vartheta\!\int\!\big[&
  4\kappa_0 |f_x|^2+\kappa_0|\nabla f|^2-\tfrac12 e^g|\eL V|^2\\
  &+\big(\tfrac34\kappa_0 \pi_g^2+\beta(\pi_g-\kappa_0 x/2)\big)|f|^2\big]\,\mathrm{d}y .
\end{aligned}
\]
As $\pi_g\ge2\kappa_0x\ge8$, the last term involving $\beta$ is nonnegative. In the interior
\[
 \tfrac12 e^g|\eL v|^2\le(\varepsilon_0')^2
       (|\nabla f|^2+\pi_g^2|f|^2),\qquad
 (\varepsilon_0')^2=\kappa_0/16 .
\]
After absorption, the coefficients of $|\nabla f|^2$ and $\pi_g^2|f|^2$ are at least $15\kappa_0/16$ and $11\kappa_0/16$, respectively. Since $e^g W[v]\le2|\nabla f|^2+\pi_g^2|f|^2$, this leaves at least $(\kappa_0/4)e^gW[v]$ in the interior.
\smallbreak

On both cutoff layers $|\mathcal LV|^2\le CW[v]$. Since $\beta(\sigma_0-s)\le\kappa_0 b/2$, we have
\[
 g\le
 \begin{cases}
 \kappa_0ab+\kappa_0 x^2,&a<x<2a,\\
 2\kappa_0x^2,&b/2<x<b .
 \end{cases}
\]
By \eqref{eq:fixed-X}, the two errors are at most $Ce^{\kappa_0ab}\mathcal I_0$ and $C\mathcal I_0$, respectively.
At $s=\sigma_0$, $q_g<0$ and $g=\kappa_0x^2$. The choice of $\sigma_0$ and $(1+x^2)e^{\kappa_0x^2}\le Ce^{2\kappa_0x^2}$ bound the gradient energy by $C\mathcal I_0$. At $s=0$, $g\le(3\kappa_0/2)bx\le bx/2$ and $|q_g|\le Cb^2$. Consequently
\[
 \vartheta(\sigma_0)E_g(\sigma_0)\le C\mathcal I_0,\qquad
 -E_g(0)\le Cb^2e^{-ab/2}\int_{a<x<b}e^{bx}|v(0)|^2\,\mathrm{d}y\le C .
\]
Integrating the energy inequality and absorbing the fixed factor $4/\kappa_0$ into $C$ gives
\[
 \int_0^{\sigma_0}\!\int_{2a<x<b/2} e^g W[v]\,\mathrm{d}y\,\mathrm{d}s
 \le C e^{\kappa_0 ab}.
\]
For $s\le1/2$, $\sigma_0-s\ge1/6$ gives $g\ge\kappa_0 bx/12$. For $x\ge64a$, $(1/12-1/32)x\ge2a$ implies $e^{\kappa_0 bx/32}\le e^{-2\kappa_0ab}e^g$, proving \eqref{eq:half}. The constants may depend on the fixed number $\kappa_0$.
\end{proof}
\smallbreak

Now, we turn to the proof of Proposition~\ref{prop:improve}. We may repeat the selection with a smaller width. The stopping point and the regular time interval may both change.
\smallbreak

\begin{proof}[Proof of
Proposition~\ref{prop:improve}]\textbf{Fixing the parameters.}
Take the constant $C_0$ from Lemma~\ref{lem:stop}. Increase $A_0$ so that $\sqrt{C_0+1}/A_0\le2^{-22}$. Keep $h_0=A^{-5}$ and, before making a new selection, prescribe
\begin{equation}\label{eq:alternative-width}
 d=A^{140},\quad L=A^{400},\quad J_*=\lceil12\log A\rceil,\quad
 \ell_j=10\cdot 2^{7j},\quad U_j=L\,2^{-1-28j}.
\end{equation}
Apply Lemma~\ref{lem:stop} afresh with this $L$. Its conclusions give \eqref{eq:stop-summary}, in particular $S\le(C_0+1)A^{-2}$. Lemmas~\ref{lem:back}, \ref{lem:epoch} and \ref{lem:target} apply to the new point and $d=A^{140}$. Use \eqref{eq:target-ball} and \eqref{eq:slab-coordinates} for this choice. For $0\le j\le J_*$,
\[
 \ell_j\le1280 A^{84\log 2}\le A^{60},\qquad
 U_j\ge2^{-29} L A^{-336\log 2}\ge LA^{-234}=A^{26}d.
\]
The ceiling in $J_*$ costs at most the fixed factors $2^7$ and $2^{28}$ in the two endpoint estimates. They can be absorbed since $84\log2<60$ and $336\log2<234$.
\smallbreak

\textbf{Repeating the weighted iteration.}
Suppose \eqref{eq:terminal} fails for the new parameters. Set $s_0=0$, $\rho_j^2=S-s_j$ and use the $\ell_j,U_j$ of \eqref{eq:alternative-width} in \eqref{eq:iter-data}. Then $\mathcal Y_0\le1$. For $s_j<s_*+h_0/2$ with $\mathcal Y_j\le1$ put
\[
 a=2\ell_j/\rho_j,\qquad b=U_j/(2\rho_j),\qquad
 v(\theta,X,\Xi)=\rho_j^{3/2}\mu(\rho_j\Xi)^{1/2}
 w(s_j+\rho_j^2\theta,\rho_j X,\rho_j\Xi).
\]
For every step with $j<J_*$ and all sufficiently large $A$, the preceding endpoint bounds imply
\[
 \rho_j\le\sqrt S\le2^{-22},\qquad
 a\ge20/\sqrt S\ge2^{22},\qquad
 \frac ba=\frac{U_j}{4\ell_j}\ge\frac{A^{106}}4\ge256 .
\]
Thus $\max(4\rho_j^2,2\rho_j)\le2^{-12}$. Together with \eqref{eq:drift} and the ensuing slice and trace bounds, this verifies all hypotheses of Lemma~\ref{lem:half} uniformly in $j$. To convert the conclusion back to the original coordinates, note that $64a\rho_j=128\ell_j$, $b\rho_j/2=U_j/4$, $ab=\ell_jU_j/\rho_j^2$ and $\kappa_0 bX/32=\kappa_0 U_j z/(64\rho_j^2)$. Dropping the gradient term and multiplying by $\rho_j^2$ gives
\begin{equation}\label{eq:fast-transfer}
 \begin{aligned}
 &\int_{s_j}^{s_j+\rho_j^2/2}\!\int_{128\ell_j<z<U_j/4}
   e^{\kappa_0 U_jz/(64\rho_j^2)}\,\mu|w|^2\,\mathrm{d}z\,\mathrm{d}\xi\,\mathrm{d}s\\
 &\hspace{26mm}\le C\rho_j^2 e^{-\kappa_0\ell_jU_j/\rho_j^2}.
 \end{aligned}
\end{equation}
Average the spatial integral in \eqref{eq:fast-transfer} on $s_j+[\rho_j^2/4,\rho_j^2/2]$. Dividing by the length $\rho_j^2/4$ gives a time $s_{j+1}$ at which this integral is at most $4Ce^{-\kappa_0\ell_jU_j/\rho_j^2}\le1$. The last inequality is uniform because $\ell_j\ge10$, $U_j\ge A^{26}d$ and $\rho_j^2\le1$. Since $\ell_{j+1}=128\ell_j$ and $U_{j+1}=\kappa_0U_j/256$,
\[
 \tfrac12\rho_j^2\le\rho_{j+1}^2\le\tfrac34\rho_j^2,
 \qquad
 \frac{U_{j+1}/\rho_{j+1}^2}{\kappa_0 U_j/(64\rho_j^2)}
 =\frac{\rho_j^2}{4\rho_{j+1}^2}\le\tfrac12.
\]
The new interval $(\ell_{j+1},U_{j+1})$ lies in $(128\ell_j,U_j/4)$ and the new slope is at most half of the output slope. This proves $\mathcal Y_{j+1}\le1$. If the iteration runs to $J_*$, then
\[
 \rho_{J_*}^2\le S(3/4)^{J_*}\le (C_0+1)A^{-2-12\log(4/3)}
 \le A^{-5}/2 ,
\]
because $12\log(4/3)>3$. By \eqref{eq:stop-summary}, the remaining time is then at most $S-(s_*+h_0/2)$. Thus by this step the intervals $[s_j,s_{j+1}]$ cover $[0,s_*+h_0/2]$ without gaps.
\smallbreak

\textbf{Comparison and counting.}
For $x\in\mathcal D$ we have $128\ell_j<d/3<z<2d<U_j/4$ and $\mu\ge e^{-d}$. Since $U_j\ge A^{26}d$ and $\rho_j^2\le1$, the weight in \eqref{eq:fast-transfer} is at least $\exp(\kappa_0 A^{26}d^2/192-d)$. Restrict each step to $[s_j,s_{j+1}]\times\mathcal D$ and sum. The time intervals cover $-I^+$ and $\sum_j\rho_j^2\le4S$. Lemma~\ref{lem:target} therefore gives
\[
 e^{-C_1 A^{17}d^2}\le\int_{I^+}\!\int_{\mathcal D}|\omega(t,x)|^2\,\mathrm{d}x\,\mathrm{d}t
 \le 4CS\exp(-\kappa_0 A^{26}d^2/192+d).
\]
Using $S\le1$ and taking logarithms would give
\[
 \frac{\kappa_0}{192}A^9\le C_1+\frac{d+\log(4C)}{A^{17}d^2},
\]
which is impossible for large $A$. This proves \eqref{eq:terminal} on the new slab. The first inequality of \eqref{eq:cubic-slab} applies since $S\ge h_0$ and \eqref{eq:slab-bounds} holds. Now $L=A^{400}$ and $h_0=A^{-5}$ give $L^2/h_0=A^{805}$ and $N(4+L)=O(A^{403})$. Consequently,
\[
 \int_{\Omega}|u(0)|^3
 \ge c A^{-800}e^{-3A^{805}/4}\ge e^{-A^{805}},
 \qquad x_{*,1}+4+L\le N(4+L)\le A^{405}.
\]
Indeed, $800\log A-\log c\le A^{805}/4$ for large $A$. Applying \eqref{eq:count} and the proof of Theorem~\ref{thm:blowup} with $(P,Q)=(405,805)$ now gives both conclusions. In particular, the coefficient of $A^{805}$ in the inner exponential remains one. For $2\le A<A_0$ the coarse bound again follows by applying the estimate at $A_0$ and increasing $C$.
\end{proof}
\smallbreak

\subsection{Spatial derivatives and a frequency restriction}
For $j=0,1$ the following estimate has the same time scaling as \cite[Theorem~1.2]{T}. A single induction gives all orders.
\begin{corollary}\label{cor:derivatives}
Let $(u,p)$ be a classical solution on $[0,T]$ satisfying \eqref{eq:critical}, and take $Q=Q_0$ or $Q=805$. For every integer $j\ge0$ there is a constant $C_j$ depending only on $j$ such that
\begin{equation}\label{eq:derivatives}
 \sup_{0<t\le T}\left(t^{(j+1)/2}\|\nabla^j u(t)\|_\infty+
 t^{(j+2)/2}\|\nabla^j\omega(t)\|_\infty\right)
 \le \Ex_2(C_j A^Q).
\end{equation}
\end{corollary}
\begin{proof}
Fix $0<t\le T$. Set $D_A=\Ex_2(CA^Q)$ and $M=\sqrt{2/t}\,D_A$. Applying Theorem~\ref{thm:regularity} or Proposition~\ref{prop:improve} on $[0,s]$, as appropriate, gives $\sup_{t/2\le s\le t}\|u(s)\|_\infty\le M$. Since $M^{-2}\le t/2$, the rescaling
\[
 v(\theta,y)=M^{-1}u(t+M^{-2}\theta,M^{-1}y),\qquad -1\le\theta\le0,
\]
gives $\|v\|_{L^\infty([-1,0]\times\mathbb R^3)}\le1$. Let $\mathbb P$ denote the Leray projection and $G$ the heat kernel on $\mathbb R^3$. Then
\[
 \|\nabla G(s)\|_1+\|e^{s\Delta}\mathbb P\operatorname{div}\|_{L^\infty\to L^\infty}
 \lesssim s^{-1/2}.
\]
Indeed, the entries of the second kernel are linear combinations of $\partial_\ell G(s)$ and $\int_s^\infty\partial_i\partial_j\partial_\ell G(\sigma)\,d\sigma$, as follows by taking Fourier transforms. Moreover $\int_s^\infty\|\nabla^3G(\sigma)\|_1\,\mathrm{d}\sigma\lesssim\int_s^\infty\sigma^{-3/2}\,\mathrm{d}\sigma=2s^{-1/2}$. We need no separate $L^\infty$ bound for $\mathbb P$.
\smallbreak

Assume that all derivatives of order at most $k-1$ are bounded by a constant depending only on $k$ on $[-2^{1-k},0]$. For $k=1$ this follows from normalization. Choose $[s_0,s_0+h]$ in this interval with $0<h\le2^{-k}$ and put
\[
 \mathfrak B_h=\sup_{0<r\le h}\sqrt r\,\|\nabla^k v(s_0+r)\|_\infty .
\]
Classical regularity implies $\mathfrak B_h<\infty$. Differentiate the integral equation in Step~2 of Appendix~\ref{app:cont} $k$ times. In the free term put one derivative on the heat kernel. In the nonlinear term the product rule and induction give
\[
 \|\nabla^k(v\otimes v)(s_0+\sigma)\|_\infty
 \le C_k\big(1+\|\nabla^k v(s_0+\sigma)\|_\infty\big)
 \le C_k(1+\mathfrak B_h\sigma^{-1/2}).
\]
Using the kernel bound, we obtain
\[
 \|\nabla^k v(s_0+r)\|_\infty
 \le C_k r^{-1/2}
 +C_k\int_0^r(r-\sigma)^{-1/2}(1+\mathfrak B_h\sigma^{-1/2})\,\mathrm{d}\sigma .
\]
Since $\int_0^r (r-\sigma)^{-1/2} \,\mathrm{d}\sigma =2\sqrt{r}$ and $\int_0^r(r-\sigma)^{-1/2}\sigma^{-1/2}\,\mathrm{d}\sigma=\pi$, multiplying by $\sqrt r$ and taking the supremum gives
\[
 \mathfrak B_h\le C_k(1+h)+C_k\pi\sqrt h\,\mathfrak B_h .
\]
Fix $h=\min\{2^{-k},(2\pi C_k)^{-2}\}$. Then $\mathfrak B_h\le2C_k(1+h)$. For each $s\in[-2^{-k},0]$, choose $s_0=s-h\ge-2^{1-k}$. Evaluating at $r=h$ gives $\|\nabla^k v(s)\|_\infty\le 2C_k(1+h)h^{-1/2}$, which completes the induction. Scaling back gives $\|\nabla^j u(t)\|_\infty\le C_j M^{j+1}$ and $\|\nabla^j\omega(t)\|_\infty\le C_j M^{j+2}$. Increasing $C_j$ in \eqref{eq:derivatives} absorbs the fixed powers of $D_A$.
\end{proof}

\begin{corollary}[Frequency restriction]\label{cor:frequency}
Fix $m\in C_c^\infty(\mathbb R^3\setminus\{0\})$ and $k>0$. For $N>0$, let $P_N$ be the Fourier multiplier with symbol $m(\xi/N)$. Let $(u,p)$ be a classical solution on $[0,T]$ satisfying \eqref{eq:critical}. If $|P_Nu(t,x)|\ge A^{-k}N$ for some $0<t\le T$ and $x\in\mathbb R^3$, then
\[
 tN^2\le\Ex_2(C_{k,m} A^{805}).
\]
\end{corollary}
\begin{proof}
The kernel $N^3\check m(Nx)$ has $L^1$ norm $\|\check m\|_1$. Hence $tN^2\le A^{2k}\|\check m\|_1^2t\|u(t)\|_\infty^2$. Apply Proposition~\ref{prop:improve} on $[0,t]$ and absorb the polynomial factor into the double exponential. The implication here runs from the velocity bound to the frequency restriction. Tao \cite[Theorem~5.1]{T} uses a frequency bound to deduce the velocity estimate.
\end{proof}
smallbreak

\subsection{A cubic integral with a double-logarithmic denominator}
For logarithmic corrections to critical regularity criteria, see \cite[Remark~1.6]{T} and \cite{BPOr}. Barker and Popkin \cite[Theorem~A, arXiv v1]{Popkin} give a local criterion at each singular point of a suitable Leray--Hopf solution at its first blow-up time, with a different logarithmic correction. We use the precise speed estimate in Proposition~\ref{prop:improve} to obtain a whole-space bound for $0\le\theta<3/805$.
\begin{corollary}\label{cor:weighted}
Let $[0,T_*)$ be the maximal forward interval of a classical solution with $T_*<\infty$. Take $Q=805$ and $0\le\theta<3/Q$. With $D(z)=\log\log(e^e+z)$ one has
\begin{equation}\label{eq:orlicz}
 \limsup_{t\uparrow T_*}
 \frac{1}{\Lambda(t)^{3/Q-\theta}}
 \int_{\mathbb R^3}\frac{|u(t,x)|^3}{D(\sqrt{T_*}\,|u(t,x)|)^\theta}\,\mathrm{d}x
 \ \ge 1 .
\end{equation}
If the prefactor in \eqref{eq:orlicz} is replaced by $\Lambda(t)^{-\beta}$ with $\beta<3/Q-\theta$, the limsup is $+\infty$.
\end{corollary}
\begin{proof}
By Proposition~\ref{prop:improve} choose $r_n\uparrow T_*$ with $\|u(r_n)\|_3\ge(1-o(1))\Lambda(r_n)^{1/Q}$. The velocity estimate requires control of the norm on the whole preceding interval. Since continuity into $H^1$ implies continuity into $L^3$, choose $t_n\in[0,r_n]$ where this norm attains its maximum. Put $A_n=\|u(t_n)\|_3$. Then $A_n\ge\|u(r_n)\|_3\to\infty$, whence $t_n\to T_*$ by boundedness on compact subintervals. Since $t_n\le r_n$, monotonicity of $\Lambda$ gives $A_n\ge(1-o(1))\Lambda(t_n)^{1/Q}$.
\smallbreak

Set $X_n=P A_n^3\log A_n\,e^{A_n^Q}$, where $P=405$. For large $n$, $A_n\ge A_0$ bounds the critical norm on $[0,t_n]$ and $t_n\ge T_*/2$. Hence \eqref{eq:precise} with the improved exponents gives $\sqrt{T_*}\,\|u(t_n)\|_{\infty}\le4e^{X_n}$. Since $e^e+4e^{X_n}\le(e^e+4)e^{X_n}$,
\[
 D(\sqrt{T_*}\,\|u(t_n)\|_{\infty})
 \le\log\big(X_n+\log(e^e+4)\big)
 \le A_n^Q+O(\log A_n).
\]
Let $J_\theta(t)$ denote the integral in \eqref{eq:orlicz}. Since $D$ is increasing and $\theta\ge0$,
\[
 \begin{aligned}
 J_\theta(t_n)
 &\ge\frac{A_n^3}{D(\sqrt{T_*}\,\|u(t_n)\|_\infty)^\theta}
 \ge(1-o(1))A_n^{3-Q\theta}\\
 &\ge(1-o(1))\Lambda(t_n)^{3/Q-\theta}.
 \end{aligned}
\]
The last step uses $3-Q\theta>0$. Dividing by $\Lambda(t_n)^\beta$ gives divergence along this sequence whenever $\beta<3/Q-\theta$.
\end{proof}
\smallbreak

This argument is global. It uses the whole-space pressure estimate and adds the cubic masses of disjoint slabs. The stopping rule places no restriction on the transverse position of the exceptional point, so it does not localize \eqref{eq:orlicz} to a prescribed ball.

\appendix
\titleformat{\section}{\large\bfseries}{Appendix~\thesection.}{.65em}{}
\section{Local \texorpdfstring{$\varepsilon$}{epsilon}-regularity with linear dependence on the data}\label{app:local}
We prove Lemma~\ref{lem:epsilon} under its local hypotheses. The key is to improve the decay exponent for the pressure oscillation from $3/4$ to $3/2$ before summing the heat-kernel contributions over successive layers. This gives linear dependence on $Y$. For background see \cite{CKN,L,BP}.

\subsection{Normalization and local energy}
Evaluate $u,p$ at $(b+r^2t,y+rx)$ and multiply them by $r,r^2$, respectively. This takes $Y(r)$ to $Y(1)$ and multiplies vorticity and its gradient by $r^2,r^3$. Thus it suffices to work in $Q_1=Q_1(0,0)$. Write
\[
 E=Y(1)\le 1,\qquad \widetilde p=p-(p)_{B_1},\qquad D=\partial_t-\Delta.
\]
The space-time cutoffs between nested cylinders are smooth, take values in $[0,1]$, vanish near the bottom and sides of the outer cylinder, and equal one on the inner cylinder up to its top. We first prove a bound for $|u(0,0)|$ assuming smoothness on the closed cylinder. We apply it only to cylinders compactly contained in the original open domain, where this additional smoothness holds automatically.
\smallbreak

Choose a cutoff $\psi$ between $Q_1$ and $Q_{15/16}$. Test the equation against $2\psi u$ and use incompressibility to integrate the transport and pressure terms by parts. We may subtract a function of time from the pressure, so for $-1<s<0$ we get
\[
\begin{aligned}
 \int \psi(s)|u(s)|^2+2\int_{-1}^s\!\int\psi|\nabla u|^2
 &=\int_{-1}^s\!\int\big[|u|^2(\psi_t+\Delta\psi)
       +(|u|^2+2\widetilde p)u\cdot\nabla\psi\big]\\
 &\lesssim U(1)^2+U(1)^3+\Pi(1)U(1)\lesssim E^2.
\end{aligned}
\]
Multiply $u$ by a spatial cutoff supported in $B_{15/16}$ and equal to one on $B_{7/8}$. Apply the Sobolev inequality of Appendix~\ref{app:harm}. At each time interpolate using $3/10=(2/5)/2+(3/5)/6$, raise to the power $10/3$ and integrate in time. This gives
\[
\begin{aligned}
 \|u\|_{L_t^\infty L_x^2(Q_{7/8})}+\|u\|_{L_t^2L_x^6(Q_{7/8})}
 &\lesssim E,\\
 \|u\|_{L^{10/3}(Q_{7/8})}^{10/3}
 &\le \|u\|_{L_t^\infty L_x^2(Q_{7/8})}^{4/3}
    \|u\|_{L_t^2L_x^6(Q_{7/8})}^{2}
 \lesssim E^{10/3}.
\end{aligned}
\]
\subsection{Local pressure and the harmonic remainder}
Choose $\chi\in C_c^\infty(B_1)$ equal to one on $B_{7/8}$, extend the input of the multiplier by zero outside the ball, and set
\[
 T_{ij}=\partial_i\partial_j(-\Delta)^{-1},\qquad
 p_1=T_{ij}(\chi u_i u_j),\qquad p_2=\widetilde p-p_1.
\]
Appendix~\ref{app:harm} gives $\|p_1\|_{L^{3/2}((-1,0)\times\mathbb R^3)}\lesssim U(1)^2$. Taking divergence yields $-\Delta p=\partial_i\partial_j(u_i u_j)$, so $p_2$ is harmonic on $B_{7/8}$ at each time. On $B_{3/4}$ it equals its spatial convolution with a smooth radial probability density supported in $B_{1/16}$. Differentiating the convolution kernel and applying H\"older's inequality, we obtain
\[
 \|\nabla p_2\|_{L^{3/2}((-1,0);L^\infty(B_{3/4}))}
 \lesssim\|p_2\|_{L^{3/2}((-1,0)\times B_{7/8})}
 \lesssim \Pi(1)+U(1)^2.
\]
For $0<r\le1/2$, subtracting the ball mean at most doubles the norm of the local pressure term. For the harmonic term,
\[
 \|p_2-(p_2)_{B_r}\|_{L^{3/2}(B_r)}
 \le 2r|B_r|^{2/3}\|\nabla p_2\|_{L^\infty(B_{3/4})}.
\]
Multiply by $r^{-4/3}$ and take the $L^{3/2}$ norm in time over $(-r^2,0)$. We bound the time norm on this interval by the one on $(-1,0)$, obtaining
\begin{equation}\label{eq:pdec}
 \Pi(r)\le C r^{-4/3}U(1)^2+C r^{5/3}\Pi(1).
\end{equation}
The power is $-4/3+2+1=5/3$. The term $r^{5/3}U(1)^2$ has been absorbed into the first term. Harmonicity is used in space at fixed time, so this step requires no time derivative of the pressure.

\subsection{A first heat representation and velocity decay}
Let $G(t,x)=(4\pi t)^{-3/2}e^{-|x|^2/(4t)}$ for $t>0$, and zero otherwise. For smooth fields $\Psi$ vanishing near the sides and bottom, $\Psi=G*D\Psi$, where $*$ denotes space-time convolution with the source extended by zero outside the cylinder. Indeed, for $s<t$,
\[
 \frac{d}{ds}\big(G(t-s)*_x \Psi(s)\big)=G(t-s)*_x D\Psi(s).
\]
Integrate from the bottom time to $t$. The change of variables $x=\sqrt{t-s}\,z$ and unit mass of the heat kernel recover $\Psi(t)$ at the upper limit. Only the kernel on $0<t-s<1$ is needed. Take a cutoff $\phi$ between $Q_{3/4}$ and $Q_{5/8}$ and set $H^{(1)}=u\otimes u+p_1 \mathrm{Id}$. The product rule gives
\[
\begin{aligned}
 D(\phi u_i)={}&-\partial_j\big[\phi H^{(1)}_{ij}+2(\partial_j\phi)u_i\big]\\
 &+(\partial_j\phi)H^{(1)}_{ij}+(\phi_t+\Delta\phi)u_i-\phi\partial_i p_2.
\end{aligned}
\]
Let $(v_{\mathrm{loc}})_i=-\partial_j G*(\phi H^{(1)}_{ij})$. Since $\|\nabla G(t)\|_1=Ct^{-1/2}$, the time-truncated kernel $\mathbf1_{0<t<1}\nabla G$ belongs to space-time $L^1$. Young's inequality gives $\|v_{\mathrm{loc}}\|_{L^{3/2}(Q_{1/2})}\lesssim E^2$. For evaluation in $Q_{1/2}$ the support of each cutoff derivative is separated in time or space from the evaluation point. The corresponding kernels $G,\nabla G$ are bounded, so the $L^1$ bounds on $u,H^{(1)}$ give a contribution of $O(E)$. For the final term,
\[
 \|G*(\phi\nabla p_2)\|_{L^\infty(Q_{1/2})}
 \le\int_{-1}^0\|\nabla p_2(t)\|_{L^\infty(B_{3/4})}\,\mathrm{d}t\lesssim E.
\]
All norms in the next display are space-time norms on $Q_{1/2}$. The bound on $v_{\rm loc}$ in $L^{10/3}$ follows from $v_{\rm loc}=u-(u-v_{\rm loc})$, the local energy estimate and the finite measure of the cylinder. Interpolating with $1/3=(1/11)(2/3)+(10/11)(3/10)$ gives
\[
 \begin{aligned}
 \|u-v_{\rm loc}\|_\infty+\|v_{\rm loc}\|_{10/3}&\lesssim E,\\
 \|v_{\rm loc}\|_3&\le \|v_{\rm loc}\|_{3/2}^{1/11}
                         \|v_{\rm loc}\|_{10/3}^{10/11}
 \lesssim E^{12/11}.
 \end{aligned}
\]
Using the pointwise bound on $u-v_{\rm loc}$ and $|Q_r|^{1/3}\lesssim r^{5/3}$ yields
\begin{equation}\label{eq:udec}
 U(r)\le CrE+Cr^{-2/3}E^{12/11},\qquad 0<r\le 1/2.
\end{equation}

\subsection{Decay across scales and the improved pressure exponent}
We combine \eqref{eq:pdec} and \eqref{eq:udec}.
Let $C$ dominate the constants in the two estimates for $U,\Pi$. First fix $\theta\in(0,1/4)$ such that
\[
 C(\theta+\theta^{5/3})\le\tfrac12\theta^{3/4},\qquad
 C\theta^{5/3}\le\tfrac12\theta^{3/2}.
\]
Next choose $\varepsilon_0\in(0,1]$ so that $C(\theta^{-2/3}\varepsilon_0^{1/11}+\theta^{-4/3}\varepsilon_0)\le\theta^{3/4}/2$. If $E\le\varepsilon_0$, then $Y(\theta)\le\theta^{3/4}E$. Put $r_k=\theta^k$. The smallness condition persists on rescaling, and iteration gives $Y(r_k)\le E r_k^{3/4}$.

In particular $U(r_k)^2\le E^2 r_k^{3/2}$. To prove the same decay rate for the pressure oscillation, set $X_k=r_k^{-3/2}\Pi(r_k)$. Reapply \eqref{eq:pdec} at scale $r_k$ and divide by $(\theta r_k)^{3/2}$. The source acquires the factor $\theta^{-4/3-3/2}=\theta^{-17/6}$, whereas the coefficient of $X_k$ is $C\theta^{5/3-3/2}=C\theta^{1/6}\le1/2$. Explicitly,
\[
 \begin{aligned}
 \Pi(r_{k+1})&\le C\theta^{-4/3}U(r_k)^2+C\theta^{5/3}\Pi(r_k),\\
 X_{k+1}&\le C\theta^{-17/6}E^2+\tfrac12 X_k .
 \end{aligned}
\]
Since $X_0\le E$, we have $X_k\le E+2C\theta^{-17/6}E^2$, whence $\Pi(r_k)\lesssim_\theta E r_k^{3/2}$.

\subsection{A second heat representation and summation over layers}
In the formula for $D(\phi u_i)$ replace $H^{(1)}$ by $H^{(2)}=u\otimes u+\widetilde p\,\mathrm{Id}$ and omit $-\phi\partial_i p_2$. At $(0,0)$ the terms with cutoff derivatives are $O(E)$. In $-\partial_j G*(\phi H^{(2)}_{ij})$ the contribution from $Q_1\setminus Q_\theta$ is $O_\theta(E)$ because the kernel is bounded there.
\smallbreak

For $k\ge1$, on the layer $Q_{r_k}\setminus Q_{r_{k+1}}$ we have $\phi=1$ and $|\nabla G(-t,-x)|\le C_\theta r_k^{-4}$ by scaling. Every nonempty spatial slice $S_k(t)$ of this layer is a ball or shell centered at zero. By oddness,
\[
 \int_{S_k(t)} \partial_i G(-t,-x)\,\mathrm{d}x=0 .
\]
We may therefore subtract any function of $t$ from the pressure on this layer. We subtract the mean over $B_{r_k}$ even on shell-shaped slices. H\"{o}lder's inequality gives
\[
 \int_{Q_{r_k}}\big(|u|^2+|p-(p)_{B_{r_k}}|\big)
 \lesssim r_k^3\big(U(r_k)^2+\Pi(r_k)\big)\lesssim_\theta E r_k^{9/2}.
\]
For instance $\int_{Q_r}|u|^2\le |Q_r|^{1/3}\|u\|_{L^3(Q_r)}^2\lesssim r^{5/3+4/3}U(r)^2$. The pressure term has the same factor $r^3$. The first decay exponent $3/4$ for pressure alone would have produced the nonsummable bound $r^{-4}r^3r^{3/4}=r^{-1/4}$.
With the improved exponent, the contribution of layer $k$ is at most $C_\theta E r_k^{1/2}$. Since $\sum_{k\ge1}r_k^{1/2}=\sqrt\theta/(1-\sqrt\theta)$ and $\theta$ is fixed, we conclude that $|u(0,0)|\lesssim E$. The layerwise subtractions are legitimate before taking the limit. For a smooth solution on the closed cylinder the original convolution is absolutely convergent, and cancellation holds on every finite collection of layers.
\smallbreak

For any $(t,x)\in Q_{1/2}$ take $\rho=1/4$, so $\overline{Q_\rho(t,x)}\subset Q_1$. Subtracting the mean of $\widetilde p$ on the smaller ball gives
\[
 Y_{t,x}(\rho)\le \rho^{-2/3}U(1)+2\rho^{-4/3}\Pi(1)\le 2\cdot 4^{4/3}E .
\]
Take $\varepsilon=\varepsilon_0/(2\cdot4^{4/3})$. If $E\le\varepsilon$, the rescaled center estimate gives $\rho|u(t,x)|\le C Y_{t,x}(\rho)$. Since $\rho=1/4$ and $(t,x)$ is arbitrary, $\sup_{Q_{1/2}}|u|\le C'E$.

\subsection{Pointwise control of vorticity}
Insert $(u\cdot\nabla)u=\nabla(|u|^2/2)-u\times\omega$ in the equation and take the curl. Using $\operatorname{div}u=\operatorname{div}\omega=0$ gives
\begin{equation}\label{eq:vort}
\begin{aligned}
 D\omega&=(\omega\cdot\nabla)u-(u\cdot\nabla)\omega,\\
 D\omega_i&=\partial_j J_{ij},\qquad J_{ij}=u_i\omega_j-\omega_i u_j .
\end{aligned}
\end{equation}
For $0<\rho<R\le1/2$ take a cutoff $\zeta$ between $Q_R$ and $Q_\rho$. The divergence form gives
\[
 D(\zeta\omega_i)=\partial_j\big[\zeta J_{ij}-2(\partial_j\zeta)\omega_i\big]
 +(\zeta_t+\Delta\zeta)\omega_i-(\partial_j\zeta)J_{ij}.
\]
The bound for $u$ on $Q_{1/2}$ shows that both the tensor in brackets and the terms outside the divergence are bounded by $C_{\rho,R}|\omega|$. Substituting $x=\sqrt t\,z$ gives
\[
 \int_{\mathbb R^3}|\nabla^jG(t,x)|^{6/5}\,\mathrm{d}x=C_j t^{-(3+6j)/10},
 \qquad j=0,1.
\]
The two time exponents are $-3/10$ and $-9/10$. Thus $G$ and $\nabla G$, restricted to $0<t<1$, belong to $L^{6/5}_{t,x}$. The heat representation and Young's inequality in space-time give
\[
 \|\omega\|_{L^{q_2}(Q_\rho)}\le C_{\rho,R}\|\omega\|_{L^{q_1}(Q_R)},\qquad
 \frac1{q_2}=\frac1{q_1}-\frac16,\qquad 2\le {q_1}\le 6.
\]
Taking $s\uparrow0$ in the local energy estimate and using $|\omega|\le\sqrt2|\nabla u|$ gives the starting estimate $\|\omega\|_{L^2(Q_{1/2})}\lesssim E$. The successive estimates
\[
 L^2(Q_{16/32})\longrightarrow L^3(Q_{15/32})
 \longrightarrow L^6(Q_{14/32})\longrightarrow L^\infty(Q_{13/32})
\]
give $\sup_{Q_{3/8}}(|u|+|\omega|)\lesssim E$.

\subsection{Simultaneous control of the two gradients}
For $v$ smooth in $Q_\ell(t,x)$ up to its top center, we have
\[
 |\nabla v(t,x)|\le C\big(\ell^{-1}\|v\|_{L^\infty(Q_\ell(t,x))}
                 +\ell\|Dv\|_{L^\infty(Q_\ell(t,x))}\big).
\]
It suffices by scaling to prove the unit-cylinder case. Take a product cutoff $\zeta$ equal to one on $Q_{1/2}$ with $\nabla\zeta$ supported in $|x|\ge 1/2$. Convolve
\[
 D(\zeta v)=\zeta Dv+(\zeta_t+\Delta\zeta)v-2\partial_j((\partial_j\zeta)v)
\]
with the heat kernel and take one spatial derivative. Integrability of $\nabla G$ controls the first two terms. For the third, the Gaussian formula gives
\[
 \int_0^1\!\int_{|y|\ge 1/2}|\nabla^2 G(s,y)|\,\mathrm{d}y\,\mathrm{d}s
 \lesssim\int_0^1 s^{-1}e^{-c/s}\,\mathrm{d}s<\infty.
\]
Fix $-1/16<T'<0$ and put $Z(r)=\sup_{Q_r\cap\{t\le T'\}}(|\nabla u|+|\nabla\omega|)$. For $1/4\le r<R\le3/8$ let $\ell=R-r$. Since $r^2+\ell^2\le R^2$, the backward $\ell$-cylinder at each point under consideration lies in the larger cylinder. Its time coordinates also remain below $T'$, so \eqref{eq:vort} gives $|D\omega|\lesssim E Z(R)$ there.
\smallbreak

For the velocity, freeze time at the observation time $t$ and apply the same estimate to the time-independent field $v(s,y)=u(t,y)$. This avoids estimating the pressure gradient. Since $\operatorname{div}u=0$,
\[
 (\partial_s-\Delta_y)v=-\Delta_y u(t,y)=\curl_y\omega(t,y).
\]
At the frozen time, the spatial ball $B(x,\ell)$ lies in $B_R$ and $-R^2<t\le T'$. Thus the right-hand side is bounded by $CZ(R)$ throughout the auxiliary cylinder. The gradient of $v$ at the top center equals $\nabla u(t,x)$. We obtain
\[
 |\nabla\omega|\lesssim\ell^{-1}E+\ell E Z(R),\qquad
 |\nabla u|\lesssim\ell^{-1}E+\ell Z(R).
\]
Adding and using $E\le1$ gives $Z(r)\le CE/(R-r)+C(R-r)Z(R)$. Put $r_*=1/4+\delta_1\le3/8$ and $Z_*=\sup_{1/4\le r<r_*}(r_*-r)Z(r)$. Since $T'<0$, compactness gives $Z_*<\infty$. For $d=r_*-r$ and $R=(r+r_*)/2$ we have $R-r=r_*-R=d/2$, whence
\[
 dZ(r)\le2CE+\tfrac C2 d^2 Z(R)\le2CE+C\delta_1 Z_* .
\]
Taking the supremum and fixing $C\delta_1\le1/2$ yields $Z_*\le4CE$, hence $Z(1/4)\le Z_*/\delta_1\lesssim E$, uniformly in $T'$. Let $T'\uparrow0$ and undo the scaling to obtain \eqref{eq:eps}. Continuity gives the top-face assertion.\hfill\(\square\)

\section{Auxiliary harmonic analysis}\label{app:harm}
We give the spatial estimates used in Section~\ref{sec:local} and Appendix~\ref{app:local}, with Fourier kernel $e^{-2\pi\mathrm{i} x\cdot\xi}$. We distinguish the full pressure multiplier from its ordinary integral kernel away from the support.
\subsection{Divergence, curl and the Sobolev inequality}
For a smooth compactly supported vector field $v$, pair $-\Delta v=\operatorname{curl}\operatorname{curl}v-\nabla\operatorname{div}v$ with $v$. Integration by parts using $\operatorname{div}(v\times w)=w\cdot\operatorname{curl}v-v\cdot\operatorname{curl}w$ yields
\[
 \|\nabla v\|_2^2=\|\operatorname{curl}v\|_2^2+\|\operatorname{div}v\|_2^2.
\]
In particular, for a divergence-free field $u$ and a smooth compactly supported cutoff $\chi$, the product rule gives 
\begin{align*}
\|\nabla(\chi u)\|_2\le \|\chi\omega\|_2+2\||\nabla\chi||u|\|_2.
\end{align*}
\smallbreak

The Sobolev inequality on $\mathbb R^3$ gives $\|v\|_6\le C\|\nabla v\|_2$ for $v\in H^1$. Applying it to $v=\chi u$ and using the preceding estimate yields
\[
 \|\chi u\|_6\lesssim\|\chi\omega\|_2+\||\nabla\chi|\,|u|\|_2 .
\]

\subsection{The Newtonian potential and the harmonic remainder}
Let $\Gamma(x)=(4\pi|x|)^{-1}$. Then $\Delta \Gamma=0$ off the origin and $-\int_{\partial B_r}\partial_{\mathbf n} \Gamma\,dS=1$, where $\mathbf n$ points out of the ball. The exterior domain has the opposite normal on its inner boundary. Integrating by parts against a test function $\varphi$ on $\mathbb R^3\setminus B_r$ gives
\[
 \int_{\mathbb R^3\setminus B_r}\Gamma(-\Delta\varphi)
 =\int_{\partial B_r}\big(\Gamma\partial_{\mathbf n}\varphi-\varphi\partial_{\mathbf n} \Gamma\big)\,\mathrm{d}s
 \longrightarrow \varphi(0).
\]
The first term is $O(r)$ and the second is the spherical average of $\varphi$, proving $-\Delta \Gamma=\delta_0$. If $H_{\mathrm{har}}$ is harmonic in a neighborhood of the closed ball $\overline{B(x,r)}$, then
\[
 \frac{d}{dr}\left(\frac{1}{|\partial B_r|}\int_{\partial B(x,r)} H_{\mathrm{har}}\,\mathrm{d}s\right)
 =\frac{1}{|\partial B_r|}\int_{B(x,r)}\Delta H_{\mathrm{har}}=0.
\]
Letting the radius tend to zero gives the spherical mean formula. Integrating radially and applying Cauchy--Schwarz gives
\[
 H_{\rm har}(x)=\frac{1}{|B_r|}\int_{B(x,r)}H_{\rm har}(y)\,\mathrm{d}y,\qquad
 |H_{\rm har}(x)|\le |B_r|^{-1/2}\|H_{\rm har}\|_{L^2(B(x,r))}.
\]
Letting $r\to\infty$ shows that every harmonic $L^2$ function on the whole space vanishes. For a distributional harmonic function first mollify in the interior. Each mollification agrees with its convolution against a fixed smooth radial probability density supported in a sufficiently small ball. Passing to the limit in distributions gives the same identity and a smooth representative. This justifies the convolution used in Appendix~\ref{app:local}.

\subsection{Boundedness of the pressure multipliers}
Fix $i,j$ and put $\mathcal{T}=T_{ij}=\partial_i\partial_j(-\Delta)^{-1}$ with Fourier symbol $-\xi_i\xi_j/|\xi|^2$. Plancherel gives $\|\mathcal{T}g\|_2\le\|g\|_2$. For smooth compactly supported $g$, the function $\partial_i\partial_j(\Gamma*g)$ is smooth on compact sets and $O(|x|^{-3})$ at infinity, hence in $L^2$. Its Laplacian agrees with that of $\mathcal{T}g$, so the previous subsection gives equality. Off the support of $g$, $\mathcal{T}g$ is ordinary convolution with $K_{ij}=\partial_i\partial_j \Gamma$, where
\begin{equation}\label{eq:kernel}
 K_{ij}(x)=\frac{3x_i x_j-|x|^2\delta_{ij}}{4\pi|x|^5},\qquad
 |K_{ij}(x)|\lesssim |x|^{-3},\qquad|\nabla K_{ij}(x)|\lesssim |x|^{-4}.
\end{equation}
The precise distributional formula is
\[
 \partial_i\partial_j\Gamma=\operatorname{p.v.}K_{ij}-\tfrac13\delta_{ij}\delta_0 .
\]
Integrate by parts against a test function $\varphi$ on $|x|>r$. Since $\partial_j\Gamma=-x_j/(4\pi|x|^3)$, the inner boundary term satisfies
\[
 -\frac{1}{4\pi}\int_{\mathbb S^2}\theta_i\theta_j\varphi(r\theta)\,d\theta
 \longrightarrow -\frac{\delta_{ij}}{3}\varphi(0).
\]
Spherical cancellation $\int_{\mathbb S^2}K_{ij}(\theta)\,d\theta=0$ ensures existence of the principal value. Taking the trace recovers $\Delta\Gamma=-\delta_0$.
We use the ordinary kernel only away from the singularity. For an $L^2$ input supported in a cube $\mathcal C$, approximate it in $L^2$ by smooth functions supported in the interior of the cube. The multiplier images converge in $L^2$, and Cauchy--Schwarz gives pointwise convergence of the ordinary integrals off the closed cube. Passing to a subsequence identifies the two limits almost everywhere there.
\smallbreak

\textbf{Weak type $(1,1)$ estimate.}
For $g\in L^1\cap L^2$ and $\lambda>0$, select maximal dyadic cubes ${\mathcal C}$ on which the average of $|g|$ exceeds $\lambda$. Averages tend to zero at large scales, so the selected cubes are well defined and disjoint. Since the parent has eight times the volume,
\[
 \sum_{\mathcal C} |{\mathcal C}|\le\lambda^{-1}\|g\|_1,\qquad
 \lambda<|{\mathcal C}|^{-1}\int_{\mathcal C}|g|\le8\lambda.
\]
Let $g_{\rm good}$ equal the mean $g_{\mathcal C}$ on each selected cube and $g$ elsewhere. The dyadic Lebesgue differentiation theorem gives $\|g_{\rm good}\|_\infty\le8\lambda$, and $\|g_{\rm good}\|_1\le\|g\|_1$. Set $b_{\mathcal C}=(g-g_{\mathcal C})\mathbf1_{\mathcal C}$. Then $g=g_{\rm good}+\sum_{\mathcal C}b_{\mathcal C}$, $\int b_{\mathcal C}=0$ and $\sum_{\mathcal C}\|b_{\mathcal C}\|_1\le2\|g\|_1$. The $L^2$ estimate gives
\[
 |\{|\mathcal{T}g_{\mathrm{good}}|>\lambda/2\}|\le4\lambda^{-2}\|g_{\mathrm{good}}\|_2^2
 \lesssim\lambda^{-1}\|g\|_1 .
\]
Write $c_{\mathcal C},\ell_{\mathcal C}$ for the center and side length, and $4{\mathcal C}$ for the concentric cube of four times the side length. For $x\notin 4{\mathcal C}$ cancellation gives
\[
 \mathcal{T}b_{\mathcal C}(x)=\int_{\mathcal C}\big(K_{ij}(x-y)-K_{ij}(x-c_{\mathcal C})\big)b_{\mathcal C}(y)\,\mathrm{d}y .
\]
The segment joining $x-y$ to $x-c_{\mathcal C}$ stays at a distance comparable to $|x-c_{\mathcal C}|$ from zero, since $|y-c_{\mathcal C}|\le\sqrt3\ell_{\mathcal C}/2$ and $|x-c_{\mathcal C}|\ge2\ell_{\mathcal C}$. The mean value theorem and \eqref{eq:kernel} yield
\[
 |\mathcal{T}b_{\mathcal C}(x)|\lesssim\frac{\ell_{\mathcal C}}{|x-c_{\mathcal C}|^4}\|b_{\mathcal C}\|_1,\qquad
 \int_{(4{\mathcal C})^c}|\mathcal{T}b_{\mathcal C}|\lesssim\|b_{\mathcal C}\|_1.
\]
The second bound uses $\ell_{\mathcal C}\int_{\ell_{\mathcal C}}^\infty r^{-2}\,dr=1$. The enlarged cubes have union of measure at most $64\|g\|_1/\lambda$. On its complement the integral bound applies to finite sums. Since the cubes are disjoint and $g-g_{\mathrm{good}}\in L^2$, the partial sums of the bad functions converge in $L^2$, as do their images under $\mathcal T$. Take an almost everywhere convergent subsequence and use Fatou's lemma to pass the integral bound to the limit. Chebyshev's inequality now gives
\begin{equation}\label{eq:weak}
 |\{|\mathcal{T}g|>\lambda\}|\lesssim\lambda^{-1}\|g\|_1 .
\end{equation}
\smallbreak

\textbf{Strong type $(q,q)$  estimate for $1<q<\infty$.}
For $1<q<2$ first take $g$ to be a test function. Split at $|g|=\lambda$, applying \eqref{eq:weak} to the part with $|g|>\lambda$ and the $L^2$ bound to the remainder, each at output threshold $\lambda/2$. Integrate the distribution estimate against $q\lambda^{q-1}$ and change the order of integration to get
\[
\begin{aligned}
 \|\mathcal{T}g\|_q^q
 &\lesssim_q \int |g(x)|\int_0^{|g(x)|}\lambda^{q-2}\,\mathrm{d}\lambda\,\mathrm{d}x\\
 &\quad+\int |g(x)|^2\int_{|g(x)|}^{\infty}\lambda^{q-3}\,\mathrm{d}\lambda\,\mathrm{d}x
 \lesssim_q\|g\|_q^q .
\end{aligned}
\]
At $g=0$ the integrands are taken to vanish. Density gives the $L^q$ extension. The real symbol makes $\mathcal T$ self-adjoint on $L^2$, so duality gives the result for $2<q<\infty$. The extensions agree on intersections by simultaneous smooth approximation. For a whole-space classical solution, the $L^2$ normalization of the pressure rules out a harmonic remainder. Summing over $i,j$ therefore gives
\[
 p=\sum_{i,j=1}^3T_{ij}(u_i u_j),\qquad \|p\|_q\le C_q\|u\|_{2q}^2,\qquad 1<q<\infty .
\]
For the noncompact far-field input in Section~\ref{sec:local}, first truncate at a large radius, keeping the separating gap around the evaluation ball. Smooth approximation away from that ball gives the ordinary integral formula for each truncation. The multiplier converges in $L^2$, while the convolution tail is bounded by the $L^3$ norm of $|x|^{-3}$ on the distant region times the $L^{3/2}$ norm of the input.

\needspace{14\baselineskip}
\section{Continuation criterion}\label{app:cont}
Theorem~\ref{thm:blowup} uses the following Prodi--Serrin criterion \cite{P,S}. We prove it in the classical solution class of Section~\ref{sec:intro} by restarting with a lifespan controlled by the $H^2$ norm alone. Step~2 also supplies the integral equation for Corollary~\ref{cor:derivatives}.

\begin{proposition}\label{prop:extension}
If $(u,p)$ is a classical solution on $[0,T_*)$ with $0<T_*<\infty$ and $\int_0^{T_*}\|u(t)\|_\infty^2\,\mathrm{d}t<\infty$, then $(u,p)$ admits a classical extension beyond $T_*$.
\end{proposition}

\begin{proof}
\textbf{Step 1. Time-integrated bounds.}
On a compact time interval test \eqref{eq:NS} against $u$ and $-\Delta u$. Both are divergence free, and $\int u\cdot\nabla |u|^2=0$. The spatial $L^2$ bounds and Sobolev embedding into $L^\infty$ make the products integrable, so we may integrate by parts using cutoffs at radius $R\to\infty$. This gives
\[
\begin{aligned}
 \|u(t)\|_2^2+2\int_0^t\|\nabla u(s)\|_2^2\,\mathrm{d}s&=\|u(0)\|_2^2,\\
 \tfrac12\frac{d}{dt}\|\nabla u\|_2^2+\|\Delta u\|_2^2
 &\le\|u\|_\infty\|\nabla u\|_2\|\Delta u\|_2\\
 &\le\tfrac12\|\Delta u\|_2^2+\tfrac12\|u\|_\infty^2\|\nabla u\|_2^2 .
\end{aligned}
\]
Multiply the second inequality by $2\exp(-\int_0^t\|u(s)\|_\infty^2\,\mathrm{d}s)$ and integrate. The hypothesis gives a strictly positive lower bound for the integrating factor, uniformly up to $T_*$. Plancherel's identity $\|\nabla^2u\|_2=\|\Delta u\|_2$ and the finiteness of $T_*$ give
\begin{equation}\label{eq:energyC}
 \sup_{0\le t<T_*}\|u(t)\|_{H^1}^2+\int_0^{T_*}\|u(t)\|_{H^2}^2\,\mathrm{d}t<\infty .
\end{equation}

\step{Step 2. A lifespan determined by the $H^2$ norm.}
Let $v_{\mathrm{in}}$ be divergence free and belong to every integer-order $H^m$, for example a time slice of the given solution. Write $\langle\xi\rangle=(1+4\pi^2|\xi|^2)^{1/2}$ and $\|g\|_{H^m}=\|\langle\xi\rangle^m\widehat g\|_2$. Since $\langle\xi\rangle^{-2}\in L^2(\mathbb R^3)$, Cauchy--Schwarz gives $\|\widehat g\|_1\lesssim\|g\|_{H^2}$. For $m\ge2$ use $\langle\xi\rangle^m\le C_m(\langle\xi-\zeta\rangle^m+\langle\zeta\rangle^m)$ in the Fourier convolution for the product and then apply Young's inequality to get
\begin{equation}\label{eq:productC}
 \|fg\|_{H^m}\le C_m\big(\|f\|_{H^m}\|g\|_{H^2}
 +\|f\|_{H^2}\|g\|_{H^m}\big).
\end{equation}
The Leray projection $\mathbb P$ has symbol $\mathrm{Id}-\xi\otimes\xi/|\xi|^2$ and annihilates gradients. Since $\sup_\xi 2\pi|\xi|e^{-4\pi^2t|\xi|^2}\lesssim t^{-1/2}$,
\[
 \|e^{t\Delta}\mathbb P\operatorname{div}F\|_{H^m}
 \lesssim t^{-1/2}\|F\|_{H^m}.
\]
The projected equation with initial data $v_{\mathrm{in}}$ has the integral form $v=\Phi(v)$, where
\[
 \Phi(v)(t)=e^{t\Delta}v_{\mathrm{in}}-\int_0^t e^{(t-s)\Delta}\mathbb P\operatorname{div}(v\otimes v)(s)\,\mathrm{d}s .
\]
On $X_h=C([0,h],H^2)$ the bilinear operator has norm at most $C\sqrt h$ by \eqref{eq:productC} and $\int_0^t(t-s)^{-1/2}\,ds=2\sqrt t$. To check continuity in time, split off the portion $t-s<\epsilon$. Its norm is $O(\sqrt\epsilon)$ for bounded inputs. On the remaining portion use strong continuity of the heat semigroup. On the closed ball about zero of radius $R_{\mathrm{fp}}=2(1+\|v_{\mathrm{in}}\|_{H^2})$ in $X_h$,
\[
\begin{aligned}
 \|\Phi(v)\|_{X_h}&\le R_{\mathrm{fp}}/2+C\sqrt h R_{\mathrm{fp}}^2,\\
 \|\Phi(v)-\Phi(w)\|_{X_h}&\le 2C\sqrt h R_{\mathrm{fp}}\|v-w\|_{X_h}.
\end{aligned}
\]
For $h=c_0(1+\|v_{\mathrm{in}}\|_{H^2})^{-2}$ with $c_0>0$ absolute and $4C\sqrt{c_0}\le1/2$, we have $2C\sqrt h R_{\mathrm{fp}}\le1/2$. Hence $\Phi$ maps the ball into itself and is a contraction there. Both terms in $\Phi$ are divergence free, hence so is the fixed point $v$.

\step{Step 3. Persistence of higher regularity on the same interval.}
Set $v^{[0]}=e^{t\Delta}v_{\mathrm{in}}$ and $v^{[n+1]}=\Phi(v^{[n]})$. Every iterate remains in the ball and belongs by induction to every $C([0,h],H^m)$. Fix $m\ge2$ and $\lambda>0$ and put $\mathcal N_n=\sup_{0\le t\le h}e^{-\lambda t}\|v^{[n]}(t)\|_{H^m}$. By \eqref{eq:productC},
\[
 \mathcal N_{n+1}\le\|v_{\mathrm{in}}\|_{H^m}+C_m R_{\mathrm{fp}} \mathcal N_n\int_0^\infty s^{-1/2}e^{-\lambda s}\,\mathrm{d}s
 =\|v_{\mathrm{in}}\|_{H^m}+C_m R_{\mathrm{fp}}\sqrt{\pi/\lambda}\,\mathcal N_n .
\]
Choose $\lambda=\lambda(m,R_{\mathrm{fp}})$ so that the last coefficient is at most $1/2$. Then $\sup_n \mathcal N_n\le2\|v_{\mathrm{in}}\|_{H^m}$. Removing the weight costs a factor $e^{\lambda h}$ and leaves $h$ unchanged. For $m>2$, apply H\"older's inequality in Fourier space to $g=v^{[n]}-v^{[k]}$. This gives
\[
 \|g\|_{H^m}\le\|g\|_{H^2}^{1/(m-1)}\|g\|_{H^{m+1}}^{(m-2)/(m-1)} .
\]
The $H^2$ convergence and uniform $H^{m+1}$ bound yield convergence in $C([0,h],H^m)$. Since $v\in C([0,h],H^{m+3})$, the source $\mathbb P\operatorname{div}(v\otimes v)$ is continuous in $H^{m+2}$. We may therefore move $\Delta$ onto the source in the differentiated integral. The contribution from the moving upper endpoint is the negative of the source at time $t$, giving in $H^m$
\[
 v_t=\Delta v-\mathbb P\operatorname{div}(v\otimes v).
\]
By induction and the product rule, all time derivatives are continuous in every $H^m$. Put $p_v=T_{ij}(v_i v_j)$. The multipliers in Appendix~\ref{app:harm} preserve every $H^m$ and give $\nabla p_v=-(\mathrm{Id}-\mathbb P)\operatorname{div}(v\otimes v)$. Thus the original equations hold with the same time regularity for $p_v$. Applying $\|g\|_\infty\le\|\widehat g\|_1\lesssim\|g\|_{H^2}$ to all mixed derivatives gives a classical solution on $[0,h]$.

\step{Step 4. Restarting and joining the solutions.}
By \eqref{eq:energyC} there is an $s<T_*$ such that $(T_*-s)(1+\|u(s)\|_{H^2})^2<c_0$. Otherwise $(1+\|u(s)\|_{H^2})^2\ge c_0/(T_*-s)$ for every $s$, contradicting integrability. Solve on $[0,h]$ with data $v_{\mathrm{in}}=u(s)$. Then $s+h>T_*$. On $[s,s+h]$ set
\[
 v_s(\tau)=v(\tau-s),\qquad p_s(\tau)=p_v(\tau-s).
\]
For any $s<t<T_*$ put $z=v_s-u$ on $[s,t]$. The nonlinear difference is $(v_s\cdot\nabla)z+(z\cdot\nabla)u$. The first term pairs to zero with $z$ because $\operatorname{div}v_s=0$. Hence
\[
 \frac12\frac{\mathrm{d}}{\mathrm{d}\tau}\|z\|_{2}^2+\|\nabla z\|_{2}^2
 \le\|\nabla u\|_{\infty}\|z\|_{2}^2 .
\]
Since $z(s)=0$ and $\|\nabla u\|_{\infty}$ is bounded on $[s,t]$, Gronwall's inequality gives $z=0$ there. At each such time $p_s-p$ is spatially constant and belongs to $L^2(\mathbb R^3)$, so it vanishes. As $t<T_*$ was arbitrary, the two solutions agree on the whole overlap and $(v_s,p_s)$ extends $(u,p)$ beyond $T_*$.
\end{proof}

	\noindent \section*{Funding}
 This work was supported in part by the National Natural Science Foundation of China (grant nos.~12571252 and 11401202) and the Natural Science Foundation of Hunan Province (grant no.~2023JJ10059). 


\section*{Data Availability Statement}
No datasets were generated or analyzed in this theoretical study.

\section*{Conflict of interest}
The authors declare that they have no conflicts of interest in this work.

\section*{Disclosure on AI use} 

The present paper is based on our earlier primary draft. Before using generative AI, the authors developed the main ideas and proof strategy and completed a preliminary draft. They used OpenAI's ChatGPT to help explore and check mathematical arguments, develop and refine proofs, strengthen the main results, and revise the exposition. The authors take full responsibility for the mathematical
results, proofs and all other contents of the manuscript.


\linespread{1.0}


\small
\begin{thebibliography}{FHW}
\interlinepenalty=10000
\setlength{\parskip}{0pt}
\setlength{\itemsep}{2.6pt plus .5pt minus .5pt}

\bibitem{B} T. Barker,
\textit{Localized quantitative estimates and potential blow-up rates for the Navier--Stokes equations},
SIAM J. Math. Anal. \textbf{55} (2023), 5221--5259.

\bibitem{Popkin} T. Barker and H. Popkin,
\textit{Quantitative estimates for the forced Navier--Stokes equations and applications},
preprint (2026). \arxiv{2602.09951}.

\bibitem{BPL} T. Barker and C. Prange,
\textit{Localized smoothing for the Navier--Stokes equations and concentration of critical norms near singularities},
Arch. Ration. Mech. Anal. \textbf{236} (2020), 1487--1541. \arxiv{1812.09115}.

\bibitem{BP} T. Barker and C. Prange,
\textit{Quantitative regularity for the Navier--Stokes equations via spatial concentration},
Comm. Math. Phys. \textbf{385} (2021), 717--792.
\arxiv{2003.06717v3}.

\bibitem{BPOr} T. Barker and C. Prange,
\textit{Mild criticality breaking for the Navier--Stokes equations},
J. Math. Fluid Mech. \textbf{23} (2021), Paper No.~66. \arxiv{2012.09776}.

\bibitem{Survey} T. Barker and C. Prange,
\textit{From concentration to quantitative regularity: a short survey of recent developments for the Navier--Stokes equations},
Vietnam J. Math. \textbf{52} (2024), 707--734.

\bibitem{CKN} L. Caffarelli, R. Kohn and L. Nirenberg,
\textit{Partial regularity of suitable weak solutions of the Navier--Stokes equations},
Comm. Pure Appl. Math. \textbf{35} (1982), 771--831.

\bibitem{ESS1} L. Escauriaza, G. Seregin and V. \v Sver\'ak,
\textit{Backward uniqueness for parabolic equations},
Arch. Ration. Mech. Anal. \textbf{169} (2003), 147--157.

\bibitem{ESS2} L. Escauriaza, G. Seregin and V. \v Sver\'ak,
\textit{$L_{3,\infty}$-solutions of the Navier--Stokes equations and backward uniqueness},
Russian Math. Surveys \textbf{58} (2003), 211--250.

\bibitem{FHW} W. Feng, J. He and W. Wang,
\textit{Quantitative bounds for critically bounded solutions to the three-dimensional Navier--Stokes equations in Lorentz spaces},
Discrete Contin. Dyn. Syst. Ser. B \textbf{37} (2026), 175--205.

\bibitem{GKP} I. Gallagher, G. S. Koch and F. Planchon,
\textit{A profile decomposition approach to the $L^\infty_t(L^3_x)$ Navier--Stokes regularity criterion},
Math. Ann. \textbf{355} (2013), 1527--1559. \arxiv{1012.0145}.

\bibitem{HNNZ} R. Hu, P.-T. Nguyen, Q.-H. Nguyen and P. Zhang, \textit{Quantitative bounds for bounded solutions to the Navier--Stokes equations in endpoint critical Besov spaces}, arXiv:2411.06483.

\bibitem{Ka} T. Kato,
\textit{Strong $L^p$-solutions of the Navier--Stokes equation in $\mathbb R^m$, with applications to weak solutions},
Math. Z. \textbf{187} (1984), 471--480.

\bibitem{LR} Z. Lei and X. Ren,
\textit{Quantitative partial regularity of the Navier--Stokes equations and applications},
Adv. Math. \textbf{445} (2024), Paper No.~109654. 

\bibitem{Le} J. Leray,
\textit{Sur le mouvement d'un liquide visqueux emplissant l'espace},
Acta Math. \textbf{63} (1934), 193--248.

\bibitem{L} F.-H. Lin,
\textit{A new proof of the Caffarelli--Kohn--Nirenberg theorem},
Comm. Pure Appl. Math. \textbf{51} (1998), 241--257.


\bibitem{OP} W. S. O\.za\'nski and S. Palasek,
\textit{Quantitative control of solutions to the axisymmetric Navier--Stokes equations in terms of the weak $L^3$ norm},
Ann. PDE \textbf{9} (2023), Paper No.~15.

\bibitem{Pa} S. Palasek,
\textit{Improved quantitative regularity for the Navier--Stokes equations in a scale of critical spaces},
Arch. Ration. Mech. Anal. \textbf{242} (2021), 1479--1531.
\arxiv{2101.08586v2}.

\bibitem{PaD} S. Palasek,
\textit{A minimum critical blowup rate for the high-dimensional Navier--Stokes equations},
J. Math. Fluid Mech. \textbf{24} (2022), Paper No.~108. \arxiv{2111.08991}.

\bibitem{P} G. Prodi,
\textit{Un teorema di unicit\`a per le equazioni di Navier--Stokes},
Ann. Mat. Pura Appl. (4) \textbf{48} (1959), 173--182.

\bibitem{Se} G. Seregin,
\textit{A certain necessary condition of potential blow up for Navier--Stokes equations},
Comm. Math. Phys. \textbf{312} (2012), 833--845.
\arxiv{1104.3615}.

\bibitem{S} J. Serrin,
\textit{On the interior regularity of weak solutions of the Navier--Stokes equations},
Arch. Ration. Mech. Anal. \textbf{9} (1962), 187--195.

\bibitem{T} T. Tao,
\textit{Quantitative bounds for critically bounded solutions to the Navier--Stokes equations},
in \textit{Nine Mathematical Challenges---An Elucidation},
Proc. Sympos. Pure Math. \textbf{104}, Amer. Math. Soc., Providence, RI, 2021, 149--193.
\arxiv{1908.04958v2}.






\end{thebibliography}
\end{document}